\documentclass[11pt]{amsart}
\usepackage[margin=1.1in]{geometry}
\usepackage[T1]{fontenc}
\usepackage{lmodern,needspace}
\usepackage{amsmath,amssymb,amsthm}
\usepackage{xcolor,booktabs,tabularx,array}
\usepackage{hyperref}
\definecolor{links}{HTML}{0057B8}
\hypersetup{colorlinks=true,linkcolor=links,citecolor=links,urlcolor=links,
pdftitle={On two further problems of Mbekhta: hyper-range invariance and prescribed spectral radii},
pdfauthor={Yaashaa Golovanov},pdfsubject={Revision 2026-12-28, v27},
pdfkeywords={Inner inverse, hyper-range, Kato decomposition, spectral radius, zero extension}}

\newtheorem{theorem}{Theorem}[section]
\newtheorem{lemma}[theorem]{Lemma}
\newtheorem{maintheorem}{Theorem}

\newtheorem{proposition}[theorem]{Proposition}
\newtheorem{corollary}[theorem]{Corollary}
\theoremstyle{definition}
\newtheorem{question}[theorem]{Question}
\newtheorem{example}[theorem]{Example}
\theoremstyle{remark}
\newtheorem{remark}[theorem]{Remark}

\newcommand{\C}{\mathbb C}
\newcommand{\D}{\mathbb D}
\newcommand{\N}{\mathbb N}
\newcommand{\Ker}{\operatorname{Ker}}
\newcommand{\Ran}{\operatorname{Ran}}
\newcommand{\dist}{\operatorname{dist}}
\newcommand{\reg}{\operatorname{reg}}
\newcommand{\Hh}{\mathcal H}
\newcommand{\B}{B(H)}
\newcommand{\Rinf}{R^{\infty}}
\newcommand{\dsum}{\dotplus}
\newcommand{\sgn}{\operatorname{sgn}}
\newcommand{\diag}{\operatorname{diag}}

\newcommand{\norm}[1]{\left\lVert#1\right\rVert}
\newcommand{\ip}[2]{\langle #1,#2\rangle}

\newcommand{\calJ}{\mathcal J}
\numberwithin{equation}{section}
\makeatletter
\renewcommand{\paragraph}{%
  \@startsection{paragraph}{4}{\z@}{\z@}{-\fontdimen2\font}%
    {\normalfont\itshape}}
\renewcommand{\@setauthors}{
  \begin{center}
  \normalsize\authors\par
  \vspace{5pt}
  \small
  AMMOC---An International Math Circle in Honor of\par
  Vladimir Arnold and Jerrold Marsden\par
  \vspace{4pt}
  \href{mailto:golovanov@ammoc.org}{golovanov@ammoc.org}\par
  \href{https://orcid.org/0009-0004-4883-4095}{ORCID 0009-0004-4883-4095}\par
  \end{center}
}
\makeatother

\title[Two further problems of Mbekhta]{On two further problems of Mbekhta: hyper-range invariance and prescribed spectral radii}
\author{Yaashaa Golovanov}
\date{28 December 2026}
\subjclass[2020]{Primary 47A10; Secondary 47A05, 47A53}
\keywords{Inner inverse, generalized inverse, quasi-Fredholm operator, Kato decomposition, hyper-range, spectral radius, finite-dimensional zero extension, operator powers}

\begin{document}
\raggedbottom
\begin{abstract}
Mbekhta asked whether a spectral distance determines the supremum of
reciprocal spectral radii of inner inverses preserving the hyper-range,
and whether an unrestricted inner inverse realizes the prescribed radius.
We give negative answers to both questions.

Let $T$ be quasi-Fredholm of degree $d\ge1$ on a complex separable
infinite-dimensional Hilbert space. Among inner inverses $S$ of $T^d$
preserving the hyper-range, the supremum of $1/r(S)$ is the distance from
zero to the generalized spectrum of the $d$th power of the regular part
if the nilpotent summand is finite-dimensional. For an infinite-dimensional
summand, the distance is instead computed on the hyper-range. Both formulas
hold also for reflexive inner inverses.

For a weighted Hardy space multiplier $A$, we determine exactly how many
zero directions must be added to $(A^m)^{\oplus q}$ to obtain an inner
inverse of spectral radius one. The answer is $q$ for every $m,q\ge1$.
With fewer directions, every inner inverse has infinitely many eigenvalues
outside the closed unit disc, even when the copies are coupled arbitrarily.
With $q$ directions we construct a reflexive inner inverse of radius one.
This yields counterexamples to the second question in every positive degree.

\end{abstract}
\maketitle

\section{Introduction and setting}\label{sec:setting}

Consider two ways of obtaining a range of codimension two. We can square
an injective operator $A$ with closed range of codimension one, or we can
take two copies of it. Now adjoin a single zero direction to each operator.
For the multiplier constructed in Section~\ref{sec:weighted-model}, the operators
\[
 A^2\oplus0_{\C}\qquad\text{and}\qquad
 (A\oplus A)\oplus0_{\C}
\]
have the same nullity, range codimension, Fredholm index and generalized
spectrum. In both cases the infimum of the spectral radii of the inner
inverses is one. Only the first operator has an inner inverse of radius one.

This example separates two questions posed by Mbekhta
\cite[p.~245]{Mbekhta02}. One asks for a supremum under an invariance
condition. The other asks whether a prescribed value occurs when the
invariance condition is dropped. The nilpotent summand plays a different
role in each question.

\subsection*{The inverse classes}
Throughout, $H$ is a complex separable infinite-dimensional Hilbert space.
We write $B(E)$ for the bounded linear operators on a Hilbert space $E$,
$r(A)$ for the spectral radius, and $\lambda-A$ for $\lambda I-A$.
We use $\N=\{1,2,\ldots\}$, $\N_0=\N\cup\{0\}$, $\D=\{z\in\C:|z|<1\}$
and $\mathbb T=\partial\D$. Direct sums denoted by $\dsum$ are topological.
We use $\oplus$ for Hilbert direct sums.

An \emph{inner inverse} of $A$ is a bounded operator $G$ such that $AGA=A$.
It is \emph{reflexive} if also $GAG=G$. Replacing $G$ by $GAG$ gives a
reflexive inner inverse. We call this operation \emph{normalization}.
Lemma~\ref{hr:lem:normalization} explains why it preserves the spectral
radius for Kato operators. Mbekhta's definition of a generalized inverse
in \cite[\S1]{Mbekhta02} requires both equations. Of the two equations, only $AGA=A$ occurs in Problems~2 and~3.

A point $\lambda$ belongs to the regular set $\reg(A)$ if $\mu I-A$ admits
an analytic family of reflexive inner inverses in a neighborhood of
$\lambda$. Write
\[
 \sigma_g(A)=\C\setminus\reg(A),\qquad
 \Rinf(A)=\bigcap_{n\ge1}\Ran(A^n).
\]
The second space is the \emph{hyper-range}. We call $A$ regular if
$0\in\reg(A)$. On Hilbert space this is equivalent to the \emph{Kato
property} that $\Ran A$ is closed and $\Ker A\subseteq\Rinf(A)$
\cite[Th\'eor\`eme~2.6]{Mbekhta87}. Thus $\sigma_g$ denotes the Kato
spectrum. Pointwise existence of inner inverses gives a different
condition \cite[\S\S12--13]{Muller}.

Following \cite[\S2]{Mbekhta02}, let $T$ be quasi-Fredholm of degree $d\ge1$ with a Kato decomposition
\[
H=M\dsum N,\qquad TM\subseteq M,\quad TN\subseteq N,\qquad
T_0:=T|_M\text{ Kato},\quad T_N:=T|_N\text{ nilpotent}.
\]
We call $T_0$ and $T_N$ the regular and nilpotent parts of this fixed decomposition. The summands are closed and need not be orthogonal or reducing. We take the degree to be exact. Thus $N\ne\{0\}$, $T_N^d=0$, and $T_N^{d-1}\ne0$. If $N=\{0\}$, the operator is regular and has degree zero. The case $M=\{0\}$ is permitted and is the purely nilpotent case. Kato proved the semi-Fredholm decomposition, and Labrousse characterized the associated quasi-Fredholm class. See the historical account in \cite[Introduction]{Mbekhta87} and \cite[C.22.5]{Muller}.

We adopt $\dist(0,\varnothing)=+\infty$, $1/0=+\infty$, and $(+\infty)^{-d}=0$ for $d\ge1$. On the zero space the spectrum and generalized spectrum are empty and the spectral radius is taken to be zero. Define
\[
\delta(T):=\dist\bigl(0,\sigma_g(T)\setminus\{0\}\bigr).
\]
The nilpotent summand has generalized spectrum $\{0\}$ because every nonzero scalar translate is invertible and a nilpotent operator on a nonzero space cannot be Kato. Bounded similarity preserves the Kato property. A finite block-diagonal sum is Kato precisely when each block is Kato. Consequently
\[
\sigma_g(T)=\sigma_g(T_0)\cup\{0\},\qquad
\delta(T)=\dist(0,\sigma_g(T_0)).
\]
This distance lies in $(0,\infty)$ for $M\ne\{0\}$ and equals $+\infty$ for $M=\{0\}$. Here we use openness of the regular set and nonemptiness of the Kato spectrum on a nonzero space \cite[Corollary 12.4 and Theorem 12.11]{Muller}.

For the fixed decomposition and degree, set
\begin{align*}
\mathcal I_d&:=\{S\in\B:T^dST^d=T^d\},\\
\mathcal M_d&:=\{S\in\mathcal I_d:S(M)\subseteq M\},\\
\mathcal R_d&:=\{S\in\mathcal I_d:S(\Rinf(T))\subseteq\Rinf(T)\}.
\end{align*}
Their reflexive subclasses will be denoted by
\[
 \mathcal I_d^{\mathrm{ref}}
 :=\{S\in\mathcal I_d:ST^dS=S\},\qquad
 \mathcal R_d^{\mathrm{ref}}:=\mathcal R_d\cap\mathcal I_d^{\mathrm{ref}}.
\]

The \emph{radius set} of an inverse class consists of the spectral radii of
its members. We allow $+\infty$ as an attained reciprocal supremum when
a member has radius zero.

By Mbekhta's Theorem~2.7, the supremum of $1/r(S)$ over $\mathcal M_d$
is $\delta(T)^d$. The condition $S(M)\subseteq M$ refers to a choice of
decomposition. Mbekhta asks whether the intrinsic subspace $\Rinf(T)$
will do in its place \cite[pp.~240, 245]{Mbekhta02}. In our notation his
two questions read as follows.

\begin{itemize}
\item[\textbf{P2.}] Is $\sup_{S\in\mathcal R_d}1/r(S)=\delta(T)^d$?
\item[\textbf{P3.}] Does there exist $S\in\mathcal I_d$ with $r(S)=\delta(T)^{-d}$?
\end{itemize}
In P3 one may use any bounded inner inverse. In particular, a solution
need not preserve either subspace, commute with $T$ or maximize $1/r(S)$.

For an operator $D$ on $E$, we call $D\oplus0_K$ on $E\oplus K$ a
\emph{zero extension} of $D$. Here $0_K$ is zero on $K$. The number of
added zero directions is $\dim K$. When $\dim K=1$ we call the extension
scalar. A \emph{completion} specifies the blocks of an inner inverse
on the extended space.

\subsection{Principal results}
Put $W=\Rinf(T_0)$, identified with $\Rinf(T)$ by
Lemma~\ref{lem:powers}, and set $\Delta_W=\dist(0,\sigma_g(T_0^d|_W))$.
The space $W$ is closed by Lemma~\ref{lem:hyperquotient}. We call the
supremum of $1/r(L)$ over the right inverses $L$ of $T_0^d|_W$ the
right-inverse optimum.

\begin{maintheorem}[The hyper-range reciprocal supremum]\label{main:hyperrange}
In the standing separable Hilbert-space setting,
\[
 \sup_{S\in\mathcal R_d}\frac1{r(S)}
 =\sup_{S\in\mathcal R_d^{\mathrm{ref}}}\frac1{r(S)}
 =\begin{cases}
    \delta(T)^d,&\dim N<\infty,\\
    \Delta_W,&\dim N=\infty.
   \end{cases}
\]
In the second case, every bounded right inverse of $T_0^d|_W$
extends to a reflexive element of $\mathcal R_d$ with the same
spectral radius. When $\dim N=\infty$, the optimum in either
hyper-range-preserving class is attained exactly when the right-inverse
optimum on $W$ is attained.
When $\dim N=\infty$ and $W=\{0\}$, the reciprocal supremum is
$+\infty$, attained by a square-zero reflexive inner inverse.
Thus, when $\dim N=\infty$, Problem~2 has an affirmative answer precisely
when $\Delta_W=\delta(T)^d$.
\end{maintheorem}
Both parts of the formula are intrinsic. Indeed, $T_0^d|_W=T^d|_{\Rinf(T)}$.
Since $\Ker T_0^d\subseteq W$, the quotient map induces a bounded isomorphism
\[
 N\ \longrightarrow\ \Ker T^d\big/\bigl(\Ker T^d\cap\Rinf(T)\bigr).
\]
To see this, write $\Ker T^d=\Ker T_0^d\dsum N$. Its intersection with
$\Rinf(T)$ is exactly $\Ker T_0^d$. In particular the dimension of $N$
is independent of the decomposition.

The finite-dimensional assertion is Theorem~\ref{thm:finiteP2}.
The extension and the second formula are
Theorem~\ref{thm:hyperrange-formula}.
Theorem~\ref{thm:P2} gives a degree-one counterexample to Problem~2,
and Example~\ref{ex:nonzero-hyperrange} gives one with nonzero
hyper-range.

\begin{maintheorem}[Reflexive completion on an infinite summand]\label{main:completion}
If $M\ne\{0\}$ and $\dim N=\infty$, then, for every $\rho\ge0$, there
is a reflexive inner inverse $S_\rho$ of $T^d$ with
\[
 \sigma(S_\rho)=\{0,\rho\}.
\]
Consequently both the unrestricted and the reflexive radius
sets are $[0,\infty)$. If $M=\{0\}$, the unrestricted radius set
is still $[0,\infty)$, whereas the reflexive radius set is
$\{0\}$.
\end{maintheorem}
Lemma~\ref{lem:reflexive-completion} proves the completion for
every nonzero closed-range operator whose space admits a bounded
isomorphism onto a closed subspace of the zero summand, and Proposition~\ref{prop:allradii} applies it to $T_0^d$.
Hyper-range preservation is a separate condition, addressed by
Theorem~\ref{main:hyperrange}.

For a finite-dimensional zero extension the size of the summand can matter
even when the reciprocal supremum is unchanged. The following theorem gives
the precise distinction behind the opening example.

\begin{maintheorem}[Exact threshold for powers and finite copies]\label{main:threshold}
There is a bounded-below multiplication operator $A$ on a separable Hilbert
space $\Hh$, with $\sigma(A)=\overline\D$,
$\sigma_g(A)=\mathbb T$ and $\Rinf(A)=\{0\}$, for which the
following holds. For finite integers $m,q\ge1$, $k\ge0$, put
$B_{m,q,k}=(A^m)^{\oplus q}\oplus0_{\C^k}$. Then
\[
\begin{aligned}
 \{r(G):B_{m,q,k}GB_{m,q,k}=B_{m,q,k}\}
 &=\{r(G):B_{m,q,k}GB_{m,q,k}=B_{m,q,k},\
                  GB_{m,q,k}G=G\}\\
 &=\begin{cases}
      (1,\infty),&k<q,\\
      [1,\infty),&k\ge q.
    \end{cases}
\end{aligned}
\]
When $k<q$, every inner inverse has infinitely many distinct
eigenvalues outside $\overline\D$. The minimum number of
added zero directions required for radius-one attainment
is exactly $q$, independently of the positive power $m$.
\end{maintheorem}
The model and its powers are analyzed in
Section~\ref{sec:weighted-model}. Section~\ref{sec:mixed-obstruction} proves nonattainment when $k<q$
for every bounded inner inverse, including those with off-diagonal
blocks between the summands. The scalar construction in
Section~\ref{sec:rp1} supplies sharpness.
Theorem~\ref{rp3:thm:main} assembles the classification.
For $k\ge1$, $B_{m,q,k}$ has exact degree one and
$\delta(B_{m,q,k})=1$. The exponent $m$ refers only to the regular part. The case $k=0$
is a regular operator of degree zero.

Lemma~\ref{pow:lem:similarity} gives a bounded similarity
$A^m\sim C_m\oplus U^{\oplus(m-1)}$, where $C_m$ is the multiplier
on a weighted graph space $\mathcal K_m$ and $U$ is the ordinary
Hardy shift. We call the direct-sum components carrying $C_m$
weighted coordinates and those carrying $U$ ordinary Hardy coordinates.
Thus $A^2$ has one weighted coordinate and $A\oplus A$ has two.
Why should this distinction survive arbitrary choices of the inverse? In the estimate for the characteristic determinant with $q$ weighted
coordinates, finitely many ordinary Hardy coordinates, and $k$
added zero directions, the bound contains the factor
$e_m(\mu)^{q-k}$, where $e_m(\mu)$ is the norm of point evaluation
at $\mu$ on $\mathcal K_m$. Ordinary Hardy coordinates contribute polynomial
growth. The point-evaluation norms at the selected nodes decay too rapidly for
a zero-free determinant with that growth when $k<q$. This argument permits every
bounded coupling between the summands.

If $J$ has exact nilpotent degree $d$ on a finite-dimensional
space $K$, with $k=\dim K>0$, then $d\le k$ and
\[
 (A^{\oplus q}\oplus J)^d=(A^d)^{\oplus q}\oplus0_K.
\]
Corollary~\ref{rp3:cor:nilpotent} therefore gives the same threshold
$k=q$. Taking $k=d$ and $q=d+1$ yields a negative answer to
Problem~3 of every prescribed positive exact degree.

Table~\ref{tab:classification} compares the suprema with their attainment.
Its last row records the cost of requiring the original regular summand
to remain invariant.

\begin{table}[htbp]
\caption{Reciprocal suprema and attainment. In the model rows,
$J$ is nilpotent of exact degree $d$ on a nonzero space $K$;
$k=\dim K<\infty$ and $d\le k$. For these rows the hyper-range is
zero, so $\mathcal I_d=\mathcal R_d$. Zero-space conventions apply.}
\label{tab:classification}
\centering
\small
\renewcommand{\arraystretch}{1.22}
\begin{tabularx}{\textwidth}{@{}>{\raggedright\arraybackslash}X
  >{\centering\arraybackslash}p{0.19\textwidth}
  >{\centering\arraybackslash}p{0.16\textwidth}
  >{\raggedright\arraybackslash}p{0.21\textwidth}@{}}
\toprule
Operator and nilpotent summand & Inverse class &
$\sup 1/r(S)$ & Attainment\\
\midrule
General $T$, $\dim N<\infty$
& $\mathcal R_d$, $\mathcal R_d^{\mathrm{ref}}$
& $\delta(T)^d$ & Not in general\\
General $T$, $\dim N=\infty$
& $\mathcal R_d$, $\mathcal R_d^{\mathrm{ref}}$
& $\Delta_W$ & Exactly when the right-inverse
optimum for $T_0^d|_W$ is attained\\
General $T$, $M\ne\{0\}$, $\dim N=\infty$
& $\mathcal I_d$, $\mathcal I_d^{\mathrm{ref}}$ & $+\infty$
& Yes, by a square-zero inverse\\
$A^{\oplus q}\oplus J$, $1\le k<q$
& $\mathcal I_d$, $\mathcal I_d^{\mathrm{ref}}$
& $1$ & No\\
$A^{\oplus q}\oplus J$, $k\ge q$
& $\mathcal I_d$, $\mathcal I_d^{\mathrm{ref}}$
& $1$ & Yes, reflexively\\
$A\oplus0_\C$
& $\mathcal M_1$ & $1$ & No\\
\bottomrule
\end{tabularx}
\end{table}

\subsection{Relation to earlier work}

\paragraph{The invariant subspace in the distance formula.}
Badea and Mbekhta proved the regular-operator formula
\cite[Theorem~2.3]{BM99}, recalled in \cite[Th\'eor\`eme~1.1]{Mbekhta02}.
It gives the formula for $\mathcal M_d$ by restriction to $M$ and
extension by zero, as we recall in Theorem~\ref{thm:M27}.
For Fredholm $T$ one can also apply \cite[Theorem~3.2]{BM97} to $T^d$
and use Lemma~\ref{lem:powers}. A finite-dimensional nilpotent part
alone does not imply that $T$ is Fredholm.

The remark following \cite[Theorem~3.2]{BM97} asks whether one may omit
invariance of the regular summand. Mbekhta's example
\cite[p.~238]{Mbekhta02} already explains the difficulty. For
\[
 T=\begin{pmatrix}1&0\\1&0\end{pmatrix},\qquad
 G=\begin{pmatrix}0&1\\0&0\end{pmatrix}
 \quad\text{on }\C^2,
\]
we have $\delta(T)=1$. Mbekhta uses the Moore--Penrose inverse of $T$
to obtain the lower bound two for the unrestricted reciprocal supremum.
The displayed $G$ gives the exact value $+\infty$, since $TGT=T$ and
$G^2=0$. Problem~2 retains an invariance condition but requires it only
on the hyper-range.

\paragraph{The prescribed radius.}
The exponent and the quantifiers in Problem~3 matter here. Mbekhta asks
for a bounded $S$ satisfying
\[
 T^dST^d=T^d,\qquad
 \dist(0,\sigma_g(T)\setminus\{0\})=\frac1{r(S)^{1/d}}
 \quad\text{\cite[p.~245]{Mbekhta02}}.
\]
In particular, a negative answer must exclude all bounded inner inverses.
On the same page Mbekhta observes that positive answers in degree one
would imply positive answers in every degree, and that a positive answer
to his Problem~4 would imply one to Problem~3. A failure of attainment
on the regular summand alone therefore leaves Problem~3 undecided.
Theorem~\ref{main:threshold} shows exactly when an added zero summand
restores attainment for our model.

For regular Fredholm operators the attainment question already appears
in \cite[Problem~3.5]{BM97}. For $0\in\reg(C)$ the remark after
\cite[Theorem~2.3]{BM99} relates attainment to a generalized resolvent
on the largest open disc centered at zero in $\reg(C)$. We use the
convention that $G(\lambda)$ is a reflexive inner inverse of $\lambda I-C$,
depends analytically on $\lambda$ and satisfies
\[
 G(\lambda)-G(\mu)=(\mu-\lambda)G(\lambda)G(\mu)
\]
on each component. When starting from an extremizing inner inverse $L$
of $C$, one first takes $R=LCL$ by Lemma~\ref{hr:lem:normalization}.
With our sign convention the resulting power series is that of
$-R(I-\lambda R)^{-1}$. To see the role of normalization, put
$R_\lambda=R(I-\lambda R)^{-1}$ and $D_\lambda=C-\lambda I$.
The equation $RCR=R$ gives $R_\lambda D_\lambda R_\lambda=R_\lambda$.
For the other equation,
\[
 D_\lambda R_\lambda D_\lambda-D_\lambda
 =\lambda(I-CR)(I-\lambda R)^{-1}(I-RC)=0.
\]
Indeed, $I-RC$ maps into $\Ker C\subseteq\Rinf(C)$, which
$R$ preserves by Lemma~\ref{lem:invariance}, and $CR$ fixes $\Rinf(C)$.
The series converges for $|\lambda|<1/r(R)$ and subtraction gives
the resolvent identity for $-R_\lambda$.

For the distinction between the centered disc and the entire regular
set, the question of Apostol and Clancey, and Douady's example
recorded by Saphar, see \cite[Sections~1--2]{Gol}.

\paragraph{The model and the construction.}
Section~\ref{sec:weighted-model} gives the scalar model and the proof of
nonattainment used also in \cite[Section~3]{Gol}. An earlier source of
the small-value argument is Agler and McCarthy
\cite[Example~2.6, (2.4)]{AM98}. Their continuous graph model uses small
values to exclude outer functions. Here the Poisson bound for
$\log|f|$ excludes every zero-free function. For an earlier use of two
Blaschke sequences and a determinant in a different comparison problem,
see Vasyunin and Makarov \cite[pp.~25--26, 33]{VM86}.

The proof for arbitrary couplings in Section~\ref{sec:mixed-obstruction}
counts the evaluation factors that survive in a determinant.
Section~\ref{sec:rp1} constructs inverses meeting that bound.
The finite interpolation step is related to the Smith companion matrix
\cite[p.~35]{Bini}. For the method of recovering a perturbation from
residues, see also Dobosevych and Hryniv \cite[Sections~2 and~4]{DH},
who treat uniformly separated discrete spectra. Our diagonal entries
accumulate at one. After the sampling decomposition, existence at radius
one also follows from Baranov and Yakubovich \cite{BY}, as explained
at the end of Section~\ref{sec:rp1}. The direct proof gives the
characteristic function and reflexive approximants on the original
space. Section~\ref{sec:rp3} combines the two directions.

Sections~\ref{sec:infinite-completion} and~\ref{sec:hyperrange} treat the
general inverse classes. A reader interested first in the distinction
between a power and a direct sum can go from the following structural
facts to Section~\ref{sec:weighted-model}.

\Needspace{9\baselineskip}
\subsection{Structural facts}

\paragraph{A local inverse observation.}
If $aI-C$ is bounded below on a Hilbert space, it has a bounded left
inverse $L_a$. For $|\mu-a|\|L_a\|<1$, a local analytic family is given by
\begin{equation}\label{eq:local-left-inverse}
 L(\mu)=\bigl(I+(\mu-a)L_a\bigr)^{-1}L_a.
\end{equation}
It satisfies $L(\mu)(\mu I-C)=I$, so $L$ is a local analytic reflexive generalized
inverse of $\mu I-C$. Conversely, an inner inverse $G$ of an operator $D$
makes $DG$ a bounded projection onto $\Ran D$. Thus nonclosed range excludes
even a pointwise inner inverse.
For $C\oplus0_K$ with $K\ne\{0\}$, the direct sum
$L(\mu)\oplus\mu^{-1}I_K$ gives a local analytic reflexive generalized
inverse near any such $a\ne0$, after shrinking the neighborhood to avoid
zero. At zero regularity fails for $C\oplus0_K$ because the lower-right block of
any hypothetical analytic inner-inverse family near zero would satisfy
$\mu^2G_{22}(\mu)=\mu I_K$ for $\mu\ne0$, forcing a pole at zero.

\begin{lemma}[Powers and hyper-ranges]\label{lem:powers}
For the preceding decomposition, $T_0^n$ is Kato for every $n\ge1$, and
\[
\Rinf(T)=\Rinf(T_0)\dsum\{0\},\qquad
\Rinf(T_0^d)=\Rinf(T_0),\qquad
\delta(T^d)=\delta(T)^d.
\]
\end{lemma}
\begin{proof}
The assertion about Kato powers is \cite[Proposition 3.7]{Mbekhta89}.
See also \cite[Theorem 12.7]{Muller}. Since $T_N^n=0$ for $n\ge d$,
intersection of the power ranges gives the first hyper-range identity.
Cofinality of the multiples of $d$ gives the second. Polynomial spectral
mapping for $\sigma_g$ gives the distance identity
\cite[Th\'eor\`emes~5.1 and 5.6]{Mbekhta89} and \cite[Theorem~12.11(iii)]{Muller}.
\end{proof}

\begin{theorem}[{\cite[Th\'eor\`eme 2.7]{Mbekhta02}}]\label{thm:M27}
Let $T$ be quasi-Fredholm of degree $d\ge1$ with Kato decomposition $(M,N)$. Then
\[
\delta(T)^d=\sup_{S\in\mathcal M_d}\frac1{r(S)}.
\]
In the purely nilpotent case, $S=0$ realizes the value $+\infty$.
\end{theorem}
\begin{proof}
Put $A=T_0^d$. Every $S\in\mathcal M_d$ is upper triangular relative
to $H=M\dsum N$, and its restriction $G=S|_M$ satisfies $AGA=A$.
Restriction of powers gives $r(G)\le r(S)$. Conversely, every
bounded inner inverse $G$ of $A$ extends to $G\oplus0_N\in\mathcal M_d$
with the same radius. Hence
\[
 \sup_{S\in\mathcal M_d}\frac1{r(S)}
 =\sup\left\{\frac1{r(G)}:G\in B(M),\ AGA=A\right\}.
\]
If $M$ is infinite-dimensional, $A$ is Kato by
Lemma~\ref{lem:powers}, and the regular-operator formula of
Badea--Mbekhta \cite[Theorem~2.3]{BM99} identifies the right side with
\[
 \dist(0,\sigma_g(A))=\delta(T)^d,
\]
where the equality follows from Lemma~\ref{lem:powers} and the Kato
decomposition.
If $M$ is finite-dimensional and nonzero, the power ranges of $A$ eventually
stabilize, so $A$ is invertible on $\Ran A^n$ for sufficiently large $n$.
Since the Kato condition gives $\Ker A\subseteq\Ran A^n$, this
invertibility forces $\Ker A=\{0\}$. Hence $A$ is invertible on $M$.
Thus its only inner inverse is $A^{-1}$, $\sigma_g(A)=\sigma(A)$,
and the same conclusion follows
from inverse spectral mapping. Finally, if $M=\{0\}$, then $T^d=0$
and $S=0$ gives the value $+\infty=\delta(T)^d$ under the stated
conventions.
\end{proof}

\begin{lemma}[The standard invariance calculation]\label{lem:invariance}
Let $A,G$ be bounded operators on a Banach space with $AGA=A$ and $\Ker A\subseteq\Rinf(A)$. Then
\[
G(\Ran A^{n+1})\subseteq\Ran A^n\quad(n\ge0),
\qquad G(\Rinf(A))\subseteq\Rinf(A).
\]
\end{lemma}
\begin{proof}
For the Hilbert space calculation see \cite[Proposition~2.4(2)]{Mbekhta87}
and \cite[Lemma~2.2]{BM05}. See also \cite[Lemme~4.4]{Mbekhta89}
for related invariant subspaces. The argument uses only the stated
kernel inclusion and the inner equation. If $y=A^{n+1}x$, then
\[
A(Gy-A^nx)=AGA^{n+1}x-A^{n+1}x=0.
\]
Thus $Gy-A^nx\in\Ker A\subseteq\Ran A^n$, which proves the first inclusion. For $y\in\Rinf(A)$, this inclusion gives $Gy\in\Ran A^n$ for every $n$, hence $Gy\in\Rinf(A)$.
\end{proof}

\begin{corollary}[Inverse classes and the unconditional lower bound]\label{cor:lower}
Put $W=\Rinf(T_0)$. Relative to $H=M\dsum N$, a block operator $S=(S_{ij})$ belongs to $\mathcal I_d$ precisely when
\[
T_0^dS_{11}T_0^d=T_0^d.
\]
For such $S$, $S_{11}W\subseteq W$ automatically, and
\[
S\in\mathcal M_d\ \Longleftrightarrow\ S_{21}=0,
\qquad
S\in\mathcal R_d\ \Longleftrightarrow\ S_{21}|_W=0.
\]
In particular,
\[
\mathcal M_d\subseteq\mathcal R_d\subseteq\mathcal I_d,
\qquad
\sup_{S\in\mathcal R_d}\frac1{r(S)}\ge\delta(T)^d.
\]
\end{corollary}
\begin{proof}
Since $T^d=T_0^d\oplus0$, block multiplication gives the first equation. Lemma~\ref{lem:invariance}, applied to $A=T_0^d$ and $G=S_{11}$, gives $S_{11}W\subseteq W$ since Lemma~\ref{lem:powers} makes $A$ Kato and identifies $\Rinf(A)$ with $W$. Since $\Rinf(T)=W\dsum\{0\}$, its preservation is then equivalent to $S_{21}W=0$. The lower bound follows from Theorem~\ref{thm:M27} for arbitrary $N$ and $T_0$.
\end{proof}

\section{A negative answer to Problem~2 and reflexive completion}\label{sec:infinite-completion}

\begin{theorem}[A square-zero inverse preserving the hyper-range]\label{thm:P2}
Let $Ue_j=e_{j+1}$ be the unilateral shift on $\ell^2(\N_0)$ and let
$T:=U\oplus0$ on $\ell^2\oplus\ell^2$. Then $T$ is quasi-Fredholm of
degree one with Kato decomposition $(\ell^2\oplus0,0\oplus\ell^2)$,
$\delta(T)=1$ and $\Rinf(T)=\{0\}$. The operator
\[
 S':=\begin{pmatrix}U^*&-U^{*2}\\ I&-U^*\end{pmatrix}
\]
satisfies $TS'T=T$ and $S'^2=0$. Its normalization
\[
 R:=S'TS'
   =\begin{pmatrix}U^*&-U^{*2}\\ UU^*&-UU^{*2}\end{pmatrix}
\]
is a reflexive inner inverse of $T$ and satisfies $R^2=0$.
Consequently
\[
 \sup_{S\in\mathcal R_1}\frac1{r(S)}
 =\sup\left\{\frac1{r(S)}:S\in\mathcal R_1,\ STS=S\right\}
 =+\infty\ne\delta(T).
\]
Thus Problem~2 has a negative answer in general, including when reflexivity
is imposed.
\end{theorem}
\begin{proof}
For $|\lambda|<1$, $\lambda-U$ is bounded below by $1-|\lambda|$;
\eqref{eq:local-left-inverse} supplies a local analytic reflexive generalized
inverse near each interior point. For $|\lambda|>1$ it is invertible.
On $|\lambda|=1$ it is injective, but the unit vectors
\[
 x_n=n^{-1/2}\sum_{j=0}^{n-1}\lambda^{-j}e_j
 \quad\hbox{satisfy}\quad
 \|(\lambda-U)x_n\|=\sqrt{2/n}.
\]
Its range is therefore not closed. Hence $\sigma_g(U)=\mathbb T$.
The direct-sum construction for $U\oplus0$ gives regularity at every
$0<|\lambda|<1$, and the exterior translates are invertible. At boundary
points the range is not closed, while the zero-block pole excludes
regularity at zero. Thus
\[
 \sigma_g(T)=\mathbb T\cup\{0\},\qquad \delta(T)=1.
\]
Since $U$ is bounded below, it is Kato. The displayed decomposition has
nilpotent degree one, and $\Ker T=\{0\}\oplus\ell^2\not\subseteq\Ran T$
excludes degree zero. Also
$\Ran(T^n)=\Ran(U^n)\oplus0$, so $\Rinf(T)=\{0\}$ and
$\mathcal R_1=\mathcal I_1$.

Block multiplication gives
\[
 S'T=\begin{pmatrix}I&0\\U&0\end{pmatrix},\qquad TS'T=T.
\]
Moreover,
\[
 S'=\binom{U^*}{I}\begin{pmatrix}I&-U^*\end{pmatrix},
 \qquad
 \begin{pmatrix}I&-U^*\end{pmatrix}\binom{U^*}{I}=0,
\]
so $S'^2=0$. In general, if $BSB=B$ and $S^2=0$, then $R=SBS$ satisfies
\[
 BRB=B,\qquad RBR=R,\qquad R^2=SB\,S^2\,BS=0.
\]
With $B=T$ and $S=S'$, these identities show that $R=S'TS'$ is a reflexive square-zero inner inverse of $T$. Both displayed inverses
preserve the zero hyper-range, giving the asserted suprema.
\end{proof}

In the next lemma, a closed copy of the operator's space in the zero
summand supplies room for the off-diagonal blocks. Starting from a
reflexive inner inverse, the block factorization enforces both inverse
equations and a quadratic identity. This identity excludes spectral
values other than zero and the prescribed radius. The proof checks
that these values occur. Hyper-range preservation is a separate
requirement.

\begin{lemma}[Reflexive completion]\label{lem:reflexive-completion}
Let $A\in B(M)$ be nonzero with closed range, and suppose that a Hilbert
space $N$ contains a closed subspace isomorphic to $M$. For every $\rho\ge0$
there is a bounded operator $S_\rho$ on $M\dsum N$ such that, with
$B=A\oplus0_N$,
\[
 BS_\rho B=B,\qquad S_\rho BS_\rho=S_\rho,\qquad
 S_\rho^2=\rho S_\rho,\qquad \sigma(S_\rho)=\{0,\rho\}.
\]
The notation $\{0,\rho\}$ denotes $\{0\}$ when $\rho=0$.
\end{lemma}
\begin{proof}
Choose a bounded reflexive inner inverse $G$ of $A$, which exists because
the range and kernel of $A$ are closed complemented subspaces of the
Hilbert space $M$. Put $P=AG$, so
\[
 P^2=P,\qquad GP=G,\qquad PA=A.
\]
On $M\oplus M$, with $B_0=A\oplus0$, define an auxiliary completion by
\[
 Y=\binom{G}{P},\qquad Z_\rho=\begin{pmatrix}I&\rho I-G\end{pmatrix},
 \qquad
 R_\rho=YZ_\rho=
 \begin{pmatrix}G&G(\rho I-G)\\P&P(\rho I-G)\end{pmatrix}.
\]
The inner equation follows from $AGA=A$. Also
\[
 Z_\rho B_0Y=P,\qquad YP=Y,\qquad Z_\rho Y=\rho P,
\]
and therefore
\[
 R_\rho B_0R_\rho=Y P Z_\rho=R_\rho,\qquad
 R_\rho^2=\rho Y P Z_\rho=\rho R_\rho.
\]
Since $A\ne0$, we have $G\ne0$ and $R_\rho\ne0$. If $\rho>0$,
$R_\rho/\rho$ is a nonzero projection, so $\rho$ is an eigenvalue.
For every nonzero $y\in M$,
\[
 \binom{-(\rho I-G)y}{y}\in\Ker Z_\rho\subseteq\Ker R_\rho,
\]
so zero is also an eigenvalue. The polynomial identity excludes all
remaining spectral values. Explicitly, for $\lambda\notin\{0,\rho\}$,
\[
 (\lambda I-R_\rho)^{-1}
 =\lambda^{-1}I+
   \frac{1}{\lambda(\lambda-\rho)}R_\rho.
\]
For $\rho=0$, the same identity gives $R_0^2=0$ and
$\sigma(R_0)=\{0\}$.

The embedding hypothesis provides a bounded isomorphism $J:M\to N_1$
onto a closed subspace of $N$. With $N=N_1\oplus N_2$, conjugation by
$\diag(I_M,J)$ transports $R_\rho$ to $M\dsum N_1$, and extension by zero
on $N_2$ gives the matrix
\begin{equation}\label{eq:reflexive-completion}
 S_\rho=
 \begin{pmatrix}
 G&G(\rho I-G)J^{-1}&0\\
 JP&JP(\rho I-G)J^{-1}&0\\
 0&0&0
 \end{pmatrix}.
\end{equation}
The bounded identification is a similarity. It preserves the inverse
equations and spectrum, and the additional zero block adds no new
spectral value.
\end{proof}

\begin{proposition}[All radii for an infinite-dimensional nilpotent summand]\label{prop:allradii}
Let $T$ have the fixed Kato decomposition, with $\dim N=\infty$.
Then
\[
 \{r(S):S\in\mathcal I_d\}=[0,\infty).
\]
If $M\ne\{0\}$, every $\rho\ge0$ is realized by a reflexive inner inverse
$S_\rho$ of $T^d$ with $\sigma(S_\rho)=\{0,\rho\}$. In particular,
\[
 \{r(S):S\in\mathcal I_d,\ ST^dS=S\}=[0,\infty).
\]
If $M=\{0\}$, the reflexive radius set is $\{0\}$.
Problem~3 has a positive answer in all these cases, also with reflexivity.
\end{proposition}
\begin{proof}
If $M\ne\{0\}$, the operator $A=T_0^d$ is Kato and has closed range by
Lemma~\ref{lem:powers}. It is nonzero, since the zero operator on a
nonzero space is not Kato. Separability and $\dim N=\infty$ ensure that
$N$ contains a closed copy of $M$. Since $T^d=A\oplus0_N$,
Lemma~\ref{lem:reflexive-completion} gives the asserted spectra and radii.

If $M=\{0\}$, then $T^d=0$, so every bounded operator is an inner inverse;
$\rho I_H$ realizes every $\rho\ge0$. The reflexive equation reduces to
$S=0$. Finally, the required radius in Problem~3 is $\delta(T)^{-d}$.
For nonzero $M$ this is one of the radii above, and for $M=\{0\}$ it is zero.
\end{proof}

\begin{remark}[Hyper-range preservation and the completion]\label{rem:hr}
Put $W=\Rinf(T_0)$. In \eqref{eq:reflexive-completion} the lower-left block
is $JP$. Since $W\subseteq\Ran A$ and $P=AG$ is the identity on $\Ran A$,
we have $JPw=Jw$ for $w\in W$. For $M\ne\{0\}$, this completion therefore
preserves the hyper-range precisely when $W=\{0\}$.
For an arbitrary inner inverse the condition remains
$S_{21}|_W=0$, as in Corollary~\ref{cor:lower}.
In particular, $\mathcal R_d=\mathcal I_d$ when $W=\{0\}$, whereas
$\mathcal R_d=\mathcal M_d$ when $W=M$.

When $\dim N=\infty$, taking $\rho=0$ gives
$\sup_{S\in\mathcal I_d}1/r(S)=+\infty$.
When $M\ne\{0\}$, the finite radius $\delta(T)^{-d}$ in Problem~3 is a
prescribed value within this class. The hyper-range-preserving supremum
is determined below.
\end{remark}

\section{Hyper-range suprema and the nilpotent summand}\label{sec:hyperrange}

There are two places where an inner inverse preserving the hyper-range
can contribute to the spectral radius. Its restriction to the hyper-range
is a right inverse. The induced operator on the quotient must invert an
injective operator extended by zero, in the sense of the inner equation.
When $M/W\ne\{0\}$, a finite-dimensional zero summand leaves a positive
lower bound on the spectral radius of the induced operator.
A sufficiently large summand allows us to make the quotient operator
square-zero.
\subsection{Finite-dimensional nilpotent summands}

We use the Fredholm essential spectrum
$\sigma_{\mathrm e}(B)=\{\lambda:B-\lambda I\text{ is not Fredholm}\}$.
Our convention for the Fredholm index is nullity minus range codimension.
For an operator $B$ on an infinite-dimensional Hilbert space $E$, write $r_e(B)$ for the spectral radius of its image in the Calkin algebra $B(E)/\mathcal K(E)$, where $\mathcal K(E)$ is the ideal of compact operators on $E$. The following estimate concerns every inner inverse, without a hyper-range-invariance or injectivity assumption.

\begin{proposition}[The essential-radius bound]\label{prop:finiteN}
Let $T$ have the Kato decomposition of Section~\ref{sec:setting}, with $\dim N<\infty$. Then $r_e(T)>0$, and
\[
r_e(S)r_e(T)^d\ge1\qquad(S\in\mathcal I_d).
\]
In particular,
\[
r(S)\ge r_e(S)\ge r_e(T)^{-d}\ge r(T)^{-d},
\]
and
\[
\delta(T)^d\le\sup_{S\in\mathcal R_d}\frac1{r(S)}
\le\sup_{S\in\mathcal I_d}\frac1{r(S)}\le r_e(T)^d\le r(T)^d.
\]
If $\delta(T)=r_e(T)$, both suprema equal $\delta(T)^d$. This also applies when $\delta(T)=r(T)$.
\end{proposition}
\begin{proof}
Put $A=T_0^d$ and $G=S_{11}$ relative to the bounded topological decomposition $H=M\dsum N$. Then $AGA=A$. By Lemma~\ref{lem:invariance}, $G^jy\in\Ran A^{n-j}$ for $y\in\Ran A^n$ and $0\le j\le n$. Since $AG$ is the identity on $\Ran A$, these inclusions give $AG^jy=G^{j-1}y$ for $1\le j\le n$. Iterating this equality and taking $y=A^nx$ gives
\[
A^nG^nA^n=A^n\qquad(n\ge1).
\]
This is the power identity of Badea and Mbekhta \cite[Lemma~2.4]{BM05}.
So far we have used only the Kato property of $A$ and $AGA=A$.
The dimension of $N$ enters in passing to the quotient by compact operators.

Each possibly nonzero block of $S-(G\oplus0_N)$ has finite rank because its domain or range is contained in $N$. With $\pi:\B\to\B/\mathcal K(H)$ the quotient map, the preceding identity therefore gives
\[
\pi(T)^{dn}\pi(S)^n\pi(T)^{dn}=\pi(T)^{dn}.
\]
Here and below the block operators are transported to $H$ by its fixed bounded decomposition. Orthogonality is not assumed.

We check that the right side is nonzero for every $n$. The space $M$ is infinite-dimensional because $H$ is infinite-dimensional and $N$ is finite-dimensional. If $T^{dn}$ were compact, its restriction $A^n$ would be compact. Its range is closed, by Lemma~\ref{lem:powers}, so that range would be finite-dimensional. The Kato property of $A^n$ also gives $\Ker A^n\subseteq\Ran A^n$, making its kernel finite-dimensional. This would force $M$ to be finite-dimensional, a contradiction. Thus $\pi(T)^{dn}\ne0$.

Taking norms in the Calkin identity and cancelling $\|\pi(T)^{dn}\|$ yields
\[
1\le\|\pi(T)^{dn}\|\,\|\pi(S)^n\|.
\]
The spectral-radius formula, after taking $n$-th roots, proves $1\le r_e(T)^d r_e(S)$. The class $\mathcal I_d$ is nonempty because $T^d$ has closed range and its kernel is complemented on Hilbert space, so this also proves $r_e(T)>0$. The inequalities $r_e(B)\le r(B)$ follow from the quotient norm and the spectral-radius formula. Corollary~\ref{cor:lower} supplies the remaining bounds and the asserted equality cases.
\end{proof}

We next recall the structure of a Kato operator relative to its hyper-range. The proof is included to make the quotient used in the upper-bound argument explicit.

\begin{lemma}[The hyper-range quotient]\label{lem:hyperquotient}
Let $A$ be a Kato operator on a Hilbert space $M$ and put $W=\Rinf(A)$. Then $W$ is closed,
\[
A^{-1}(W)=W,\qquad A(W)=W.
\]
The induced operator $C$ on $E=M/W$ is bounded below and satisfies
\[
\Ran C^n=(\Ran A^n)/W,\qquad \Rinf(C)=\{0\}.
\]
Consequently $C$ has no eigenvalues, and $E$ is either zero or infinite-dimensional.
\end{lemma}
\begin{proof}
The closedness and preimage assertions follow from \cite[Theorem 12.15]{Muller}. For completeness, choose an inner inverse $G$ of $A$. The invariance calculation used in Proposition~\ref{prop:finiteN} gives $A^nG^nA^n=A^n$, so $A^nG^n$ is a bounded projection onto $\Ran A^n$. Every power range is therefore closed, and so is $W$.

If $Ax\in W$, then for each $n$ write $Ax=A^{n+1}y$. We have $x-A^ny\in\Ker A\subseteq\Ran A^n$, and hence $x\in W$. Also $AW\subseteq W$. Since $W\subseteq\Ran A$, the preimage assertion implies $AW=W$.

It follows that $C$ is injective. Its range $(\Ran A)/W$ is closed because $\Ran A$ is closed and contains $W$. Hence $C$ is bounded below. The same quotient calculation gives the power-range formula. If $x+W$ belongs to every such range, then $x\in\Ran A^n$ for every $n$, since $W\subseteq\Ran A^n$. Thus $x\in W$. This proves $\Rinf(C)=\{0\}$. An eigenvector for a nonzero eigenvalue belongs to every power range, and zero is excluded by injectivity. Thus there are no eigenvalues. An injective operator on a nonzero finite-dimensional space would be invertible and have full hyper-range, so that case cannot occur.
\end{proof}

The next observation follows from the triangular decomposition in
Badea and Mbekhta's proof of \cite[Theorem~3.2, p.~676]{BM05}. The
diagonal identities used there precede the use of power bounds. They
explain why we can impose the second inverse equation here.

\begin{lemma}[Radius-preserving normalization for Kato operators]
\label{hr:lem:normalization}
Let $A$ be a Kato operator on a Hilbert space $M$ and let
$G\in B(M)$ satisfy $AGA=A$.
Then $GAG$ is a reflexive inner inverse of $A$ and
\[
 r(GAG)=r(G).
\]
Both $G$ and $GAG$ preserve $\Rinf(A)$.
\end{lemma}
\begin{proof}
The inner equation gives
\[
 A(GAG)A=A,\qquad (GAG)A(GAG)=GAG.
\]
Put $W=\Rinf(A)$ and identify $M/W$ with $E=M\ominus W$.
By Lemmas~\ref{lem:invariance} and~\ref{lem:hyperquotient},
\[
 A=\begin{pmatrix}A_W&\Gamma\\0&C\end{pmatrix},\qquad
 G=\begin{pmatrix}R&X\\0&L\end{pmatrix}
 \quad\hbox{on }W\oplus E,
\]
where $A_W=A|_W$ is surjective and $C$ is injective.
The diagonal blocks of $AGA=A$ imply
\[
 A_WR=I_W,\qquad LC=I_E.
\]
Indeed, the first identity uses the surjectivity of $A_W$ and the
second the injectivity of $C$. Thus the diagonal blocks of $GAG$ are
\[
 RA_WR=R,\qquad LCL=L.
\]

For a bounded upper triangular operator, restriction and quotient
estimates for its powers bound each diagonal spectral radius by the
full radius. The block resolvent formula gives the reverse bound by
the maximum of the two diagonal radii. Consequently
\[
 r(GAG)=\max\{r(R),r(L)\}=r(G).
\]
The argument includes zero-space blocks with the stated conventions.
Invariance of $W$ under $A$ and $G$ also gives its invariance under $GAG$.
This radius identity does not assert equality of the full spectra.
\end{proof}

\begin{theorem}[Problem~2 for finite-dimensional nilpotent part]\label{thm:finiteP2}
Let $T$ have the Kato decomposition of Section~\ref{sec:setting}, with $\dim N<\infty$. Then every $S\in\mathcal R_d$ satisfies $r(S)\ge\delta(T)^{-d}$, and
\[
\boxed{\displaystyle
 \sup_{S\in\mathcal R_d^{\mathrm{ref}}}\frac1{r(S)}
 =\sup_{S\in\mathcal R_d}\frac1{r(S)}=\delta(T)^d.}
\]
Neither injectivity of $T_0$ nor equality $\delta(T)=r(T)$ is required.
\end{theorem}
\begin{proof}
Put $A=T_0^d$ and $W=\Rinf(A)=\Rinf(T_0)$, identifying $W$ with
$W\dsum\{0\}$ in $H$. For $V\in\mathcal M_d$, its restriction
$G=V|_M$ satisfies $AGA=A$ and $r(G)\le r(V)$ by restriction of
powers. Lemma~\ref{hr:lem:normalization} shows that
$(GAG)\oplus0_N$ belongs to $\mathcal R_d^{\mathrm{ref}}$ and has radius
$r(G)$. Theorem~\ref{thm:M27} therefore gives
\[
 \delta(T)^d
 \le\sup_{S\in\mathcal R_d^{\mathrm{ref}}}\frac1{r(S)}
 \le\sup_{S\in\mathcal R_d}\frac1{r(S)}.
\]
This normalization argument does not require finite-dimensional $N$.

It remains to prove the upper bound. Let $C$ act on $E=M/W$ as in
Lemma~\ref{lem:hyperquotient}. If $E=\{0\}$, then $W=M$ and
$\mathcal R_d=\mathcal M_d$, so Theorem~\ref{thm:M27} gives that bound.
Suppose $E\ne\{0\}$.

Fix $S\in\mathcal R_d$ and put $r=r(S)>0$, where positivity follows from Proposition~\ref{prop:finiteN}. Since $S$ preserves $W$, its restriction $S_W$ and its induced operator $\widehat S$ on $X=H/W$ satisfy
\[
r(S_W)\le r,\qquad r(\widehat S)\le r.
\]
Indeed, restriction and quotient norms of each power are at most the norm of $S^n$. The spectral-radius formula gives both inequalities. The zero space $W=\{0\}$ causes no difficulty and makes the following restriction step vacuous.

Write $A_W=A|_W$. For $y\in W$, choose $x\in W$ with $Ax=y$. The inner equation for $T^d$, together with $S(W)\subseteq W$, gives $A_WS_Wy=y$. Thus, for $|z|<1/r$,
\[
(A_W-z)S_W(I_W-zS_W)^{-1}=I_W,
\]
so $A_W-z$ is surjective.

Under the bounded topological identification $X=(M/W)\dsum N$, the operator induced by $T^d$ is $B=C\oplus0_N$. The induced inner equation is $B\widehat S B=B$. Injectivity of $C$ gives $\widehat S_{11}C=I_E$, and consequently
\[
\widehat S B=I_X+F,\qquad \Ran F\subseteq N.
\]
The operator $F$ is finite rank. For $|z|<1/r$, $I_X-z\widehat S$ is invertible, and
\[
(I_X-z\widehat S)^{-1}\widehat S(B-z)
=I_X+(I_X-z\widehat S)^{-1}F.
\]
Restricting this identity to $E$ and then projecting onto $E$ gives bounded $L_z\in B(E)$ and finite-rank $F_z\in B(E)$ such that
\[
L_z(C-z)=I_E+F_z.
\]
By Lemma~\ref{lem:hyperquotient}, $C-z$ is injective for every $z$. Fix $|z|<1/r$. If $C-z$ were not bounded below, there would be unit vectors $x_j$ with $(C-z)x_j\to0$. They would satisfy $x_j=L_z(C-z)x_j-F_zx_j$. Pass to a subsequence on which $F_zx_j$ converges. Then $x_j$ converges along that subsequence to a unit vector in $\Ker(C-z)$, a contradiction. This finite-rank argument avoids invoking a Calkin algebra on a possibly zero quotient.

With $E$ identified with the orthogonal complement of $W$ within $M$,
the matrix of $A-z$ is
\[
\begin{pmatrix}A_W-z&*\\0&C-z\end{pmatrix}.
\]
Surjectivity of $A_W-z$ gives
$\Ran(A-z)=W\oplus\Ran(C-z)$, which is closed because $C-z$
is bounded below. Injectivity of $C-z$ gives $\Ker(A-z)\subseteq W$.
Since $A_W-z$ is surjective, $W\subseteq\Ran(A-z)^n$
for every $n$. Thus $A-z$ is Kato for every $|z|<1/r$.
Lemma~\ref{lem:powers} and the decomposition $T^d=A\oplus0_N$ give
\[
\delta(T)^d=\dist(0,\sigma_g(A))\ge\frac1{r(S)}.
\]
This is the required upper bound. Together with the lower bound in
the reflexive class proved above, it gives both asserted equalities.
\end{proof}

\begin{remark}[Scope of the finite-dimensional conclusion]\label{rem:finiteP2}
Theorem~\ref{thm:finiteP2} identifies the same reciprocal supremum in
the hyper-range-preserving class with or without reflexivity. It
asserts neither attainment nor the same formula over all of
$\mathcal I_d$. Proposition~\ref{prop:finiteN} concerns that larger
class but has the essential-radius bound $r_e(T)^d$, not in general
$\delta(T)^d$. Problem~3 remains a distinct prescribed-radius
question. The finite-dimensional hypothesis is sufficient for
Problem~2. It can be dropped when $\mathcal R_d=\mathcal M_d$, as happens
whenever $\Rinf(T_0)=M$, regardless of $\dim N$.

Even with a one-dimensional nilpotent summand, the unrestricted
supremum can exceed the hyper-range-preserving supremum. For example, take
\[
 T=I_{\ell^2}\oplus\begin{pmatrix}1/2&0\\0&0\end{pmatrix},
 \qquad
 S=I_{\ell^2}\oplus\begin{pmatrix}2&4\\-1&-2\end{pmatrix}.
\]
Here $T$ has exact degree one and
$\sigma_g(T)=\{0,1/2,1\}$, so $\delta(T)=1/2$.
Direct multiplication gives $TST=T$, and the finite block of $S$ squares
to zero, so $r(S)=1$. If $TGT=T$, the Calkin identity $\pi(T)=1$ gives
$\pi(G)=1$, hence $r(G)\ge1$. Therefore
\[
 \sup_{G\in\mathcal I_1}\frac1{r(G)}=1=r_e(T)>\delta(T).
\]
In contrast, $\Rinf(T)=\ell^2\oplus\C\oplus\{0\}$, which $S$ does not
preserve. An inner inverse preserving this subspace restricts there to
$I_{\ell^2}\oplus2$, so it has spectral radius at least two. The diagonal
inner inverse $I_{\ell^2}\oplus2\oplus0$ attains that radius. Thus the
hyper-range-preserving reciprocal supremum is $1/2$, in agreement with
Theorem~\ref{thm:finiteP2}.
\end{remark}

\subsection{The hyper-range formula for a sufficiently large nilpotent summand}

Restricting an inner inverse that preserves the hyper-range gives a
right inverse there and the upper bound on the reciprocal supremum.
The embedding hypothesis supplies a closed copy of the quotient of
the regular summand by the hyper-range in the nilpotent summand for
the converse construction.
The extension is triangular, with the prescribed right inverse and a
square-zero operator on the diagonal, so it has the same radius as
that right inverse. For this extension, normalization preserves the
restriction and keeps the quotient operator square-zero, yielding a
reflexive extension with the same radius.

\begin{theorem}[The hyper-range supremum]\label{thm:hyperrange-formula}
Let $T$ have the fixed Kato decomposition, and put
\[
 A=T_0^d,\qquad W=\Rinf(A)=\Rinf(T_0),\qquad A_W=A|_W.
\]
Then
\begin{equation}\label{eq:hyperrange-sandwich}
 \delta(T)^d
 \le\sup_{S\in\mathcal R_d^{\mathrm{ref}}}\frac1{r(S)}
 \le\sup_{S\in\mathcal R_d}\frac1{r(S)}
 \le\dist(0,\sigma_g(A_W)).
\end{equation}
If $N$ contains a closed subspace isomorphic to $M/W$, then for every
bounded right inverse $S_W$ of $A_W$ there is
$R\in\mathcal R_d^{\mathrm{ref}}$ with $R|_W=S_W$ and
$r(R)=r(S_W)$. Consequently,
\begin{equation}\label{eq:hyperrange-formula}
 \boxed{\displaystyle
 \sup_{S\in\mathcal R_d^{\mathrm{ref}}}\frac1{r(S)}
 =\sup_{S\in\mathcal R_d}\frac1{r(S)}
 =\dist(0,\sigma_g(A_W)).}
\end{equation}
For $W=\{0\}$ the right side is $+\infty$, with the stated zero-space
conventions. The embedding hypothesis is equivalent to
$\dim N\ge\dim(M/W)$ in Hilbert dimension. It holds automatically when
$H$ is separable and $\dim N=\infty$, and also when $W=M$.
\end{theorem}
\begin{proof}
The lower bound in \eqref{eq:hyperrange-sandwich} is
the dimension-independent normalization argument at the start of
the proof of Theorem~\ref{thm:finiteP2}. The middle inequality is
inclusion of the inverse classes. By Lemma~\ref{lem:hyperquotient}, $W$ is closed,
$A_W$ is surjective, and the operator induced by $A$ on $M/W$ is bounded
below. If $W\ne\{0\}$ and $S\in\mathcal R_d$, the restriction
$S_W=S|_W$ satisfies $A_WS_W=I_W$. Indeed, surjectivity of $A_W$
gives, for each $y\in W$, an $x\in W$ with $A_Wx=y$. The inner
equation for $T^d$ then yields
$A_WS_Wy=A_WS_WA_Wx=A_Wx=y$. Restriction of powers gives
$r(S_W)\le r(S)$, and
$A_W^nS_W^n=I_W$ gives $r(A_W)r(S_W)\ge1$.
For $|z|<1/r(S_W)$,
\[
 (A_W-z)S_W(I_W-zS_W)^{-1}=I_W.
\]
Hence $A_W-z$ is surjective and therefore Kato. It follows that
\[
 \dist(0,\sigma_g(A_W))
 \ge\frac1{r(S_W)}\ge\frac1{r(S)}.
\]
For $W=\{0\}$ the upper bound is immediate from the stated convention.

We next construct the reflexive extension. If $W=M$, the operator
$R=S_W\oplus0_N$ is already reflexive because $A_WS_W=I_W$.
This also covers $M=W=\{0\}$. For $E:=M\ominus W\ne\{0\}$,
the quotient identification $M/W\simeq E$ gives
\[
 A=\begin{pmatrix}A_W&\Gamma\\0&C\end{pmatrix}
 \quad\hbox{on }W\oplus E,
\]
where $C$ is bounded below. Since $E$ is Hilbert, $C$ has a bounded
left inverse $L$. To extend $S_W$, the off-diagonal block $\Gamma$ must be taken into
account. If the first row on $W\oplus E$ is $(S_W,Y)$, then the
upper-right block of $A\left(\begin{smallmatrix}S_W&Y\\0&L\end{smallmatrix}\right)$ is $A_WY+\Gamma L$. Taking $Y=-S_W\Gamma L$ makes this zero.
We can now use the square-zero construction on the quotient.

The embedding hypothesis provides a closed subspace
$N_1\subseteq N$ and an isomorphism $J:E\to N_1$. With $N=N_1\oplus N_2$,
we define $S$ on $H=(W\oplus E)\dsum(N_1\oplus N_2)$ by
\begin{equation}\label{eq:hyperrange-extension}
 S=
 \begin{pmatrix}
 S_W&-S_W\Gamma L&0&0\\
 0&L&-L^2J^{-1}&0\\
 0&J&-JLJ^{-1}&0\\
 0&0&0&0
 \end{pmatrix}.
\end{equation}
If $W=\{0\}$, $S_W$ is the unique operator on the zero space.
The upper-left $2$-by-$2$ block $S_{11}$ satisfies
\[
 AS_{11}
 =\begin{pmatrix}I_W&0\\0&CL\end{pmatrix},
 \qquad AS_{11}A=A.
\]
Thus $T^dST^d=T^d$, and the first column of
\eqref{eq:hyperrange-extension} gives $S|_W=S_W$.

On the complementary space $E\dsum(N_1\oplus N_2)$, the diagonal block is
\[
 Z=
 \begin{pmatrix}L&-L^2J^{-1}\\J&-JLJ^{-1}\end{pmatrix}
 \oplus0_{N_2}
 =
 \binom{L}{J}\begin{pmatrix}I_E&-LJ^{-1}\end{pmatrix}
 \oplus0_{N_2},
\]
and $Z^2=0$. Relative to $W$ and this complement, $S$ is upper triangular
with diagonal blocks $S_W$ and $Z$. The usual block resolvent formula
gives $\sigma(S)\subseteq\sigma(S_W)\cup\{0\}$, so
$r(S)\le r(S_W)$. Restriction of powers gives the reverse inequality.
Consequently $r(S)=r(S_W)$.

Now put $B=T^d$ and normalize this extension by $R=SBS$.
The identity $BSB=B$ gives $BRB=B$ and $RBR=R$.
Both $B$ and $S$ preserve $W$, so $R$ does too, and
\[
 R|_W=S_WA_WS_W=S_W.
\]
Let $\widehat B$ be the operator induced by $B$ on $H/W$.
The induced operator of $R$ is $Z\widehat BZ$, and
\[
 (Z\widehat BZ)^2=Z\widehat BZ^2\widehat BZ=0.
\]
The same triangular radius argument therefore gives $r(R)=r(S_W)$.
Thus $R\in\mathcal R_d^{\mathrm{ref}}$ has all the required properties.

Every element of $\mathcal R_d$ restricts to a right inverse of $A_W$,
and every such right inverse has a reflexive extension of the same radius.
Therefore
\[
 \sup_{S\in\mathcal R_d^{\mathrm{ref}}}\frac1{r(S)}
 =\sup_{S\in\mathcal R_d}\frac1{r(S)}
 =
 \sup\left\{\frac1{r(S_W)}:A_WS_W=I_W\right\}.
\]
If $W$ is infinite-dimensional, the regular-operator formula
of Badea--Mbekhta \cite[Theorem~2.3]{BM99} applies to the surjective operator
$A_W$. Its inner inverses are exactly its right inverses, so this
supremum is $\dist(0,\sigma_g(A_W))$.
If $W$ is finite-dimensional and nonzero, $A_W$ is invertible,
$\sigma_g(A_W)=\sigma(A_W)$, and its unique right inverse is $A_W^{-1}$.
The same equality follows from the ordinary inverse spectral-mapping
formula. If $W=\{0\}$, the constructed reflexive extension has radius
zero and all three suprema are $+\infty$.
\end{proof}

\begin{corollary}[Problem~2 in the separable setting]\label{cor:P2-classification}
For the fixed Kato decomposition,
\[
 \sup_{S\in\mathcal R_d^{\mathrm{ref}}}\frac1{r(S)}
 =\sup_{S\in\mathcal R_d}\frac1{r(S)}
 =
 \begin{cases}
 \delta(T)^d,&\dim N<\infty,\\[2pt]
 \dist(0,\sigma_g(T_0^d|_{\Rinf(T_0)})),&\dim N=\infty.
 \end{cases}
\]
When $\dim N=\infty$, Problem~2 has an affirmative answer exactly when
\[
 \dist(0,\sigma_g(T_0^d|_{\Rinf(T_0)}))=\delta(T)^d.
\]
This condition is automatic when $\Rinf(T_0)=M$.
\end{corollary}
\begin{proof}
Theorem~\ref{thm:finiteP2} gives the finite-dimensional case. When $\dim N=\infty$, separability ensures that $N$ contains a closed copy of $M/\Rinf(T_0)$, so Theorem~\ref{thm:hyperrange-formula} gives the second formula.
When $\Rinf(T_0)=M$, the operator in the second distance is $T_0^d$,
whose distance is $\delta(T)^d$ by Lemma~\ref{lem:powers}.
\end{proof}

\begin{remark}[Attainment in both hyper-range classes]
\label{rem:hyperrange-attainment}
Formula \eqref{eq:hyperrange-formula} identifies a supremum.
Under its embedding hypothesis, the supremum is attained in
$\mathcal R_d$ if and only if it is attained in
$\mathcal R_d^{\mathrm{ref}}$, and these conditions hold exactly when
the corresponding supremum for right inverses of $A_W$ is achieved.
Indeed, the restriction inequalities in the proof become equalities
at any maximizing element of $\mathcal R_d$, while an optimal right
inverse has a reflexive extension with the same radius.
For $W=\{0\}$, the constructed reflexive extension has radius zero
and attains the value $+\infty$. If $W$ is finite-dimensional and
nonzero, its unique right inverse $A_W^{-1}$ attains the right-inverse
supremum. The purely nilpotent case illustrates the distinction between a supremum
and a radius set. The two suprema are $+\infty$, whereas the radius
sets are $[0,\infty)$ and $\{0\}$ by Proposition~\ref{prop:allradii}.
\end{remark}

\begin{example}[Failure with nonzero hyper-range]\label{ex:nonzero-hyperrange}
Let $U$ be the unilateral shift on $\ell^2$, and set
\[
 T=(2U^*\oplus U)\oplus0_{\ell^2}
 \quad\hbox{on }\ell^2\oplus\ell^2\oplus\ell^2.
\]
Its regular part is $T_0=2U^*\oplus U$ since the first summand is surjective
and the second is bounded below. The zero summand has degree one, and
\[
 \Ker T=\Ker(2U^*)\oplus\{0\}\oplus\ell^2
 \not\subseteq\Ran T,
\]
so the exact degree is one. The hyper-range of $T_0$ is
$W=\ell^2\oplus\{0\}$, and $A_W=2U^*$.
The generalized spectra of $U$ and $U^*$ are both $\mathbb T$.
Indeed, the interior translates of $U^*$ are surjective, the exterior ones are
invertible, and boundary translates have nonclosed range by the
closed-range theorem applied to their adjoints. Hence
\[
 \sigma_g(T_0)=2\mathbb T\cup\mathbb T,\qquad
 \delta(T)=1,\qquad
 \dist(0,\sigma_g(A_W))=2.
\]
Theorem~\ref{thm:hyperrange-formula} gives
\[
 \sup_{S\in\mathcal R_1^{\mathrm{ref}}}\frac1{r(S)}
 =\sup_{S\in\mathcal R_1}\frac1{r(S)}=2>1=\delta(T).
\]
An explicit maximizing inverse is
\[
 S=\tfrac12U\ \oplus\
 \begin{pmatrix}U^*&-U^*\\U^*&-U^*\end{pmatrix}.
\]
The $2$-by-$2$ block is a reflexive square-zero inner inverse of
$U\oplus0$, as follows directly from $U^*U=I$. The first block is a
right inverse of $2U^*$. Thus $TST=T$, $STS=S$, $S(W)\subseteq W$ and
$r(S)=1/2$. The same failure therefore occurs within the reflexive
hyper-range-preserving class.
\end{example}

\section{The weighted model and its powers}\label{sec:weighted-model}

We want an injective multiplier for which every left inverse has an
eigenvalue outside the closed unit disc. In codimension one the kernel of
a left inverse is a line. A zero of its generator at $a$ will produce the
eigenvalue $1/a$. This suggests making every nonzero function in the space
vanish somewhere, while keeping every point evaluation nonzero.

Let $H^2(\D)$ denote the usual Hardy space of holomorphic functions
with square-summable Taylor coefficients. Set
\begin{equation}\label{eq:model-space}
 r_j=1-2^{-j},\qquad w_j=e^{2\cdot4^j},\qquad
 \Hh=\left\{h\in H^2(\D):
              \sum_{j\ge1}w_j|h(r_j)|^2<\infty\right\},
\end{equation}
with inner product
\[
 \langle h,g\rangle_{\Hh}
 =\langle h,g\rangle_{H^2}
   +\sum_{j\ge1}w_jh(r_j)\overline{g(r_j)}.
\]
Why these two scales? At $r_j$, the negative logarithm of the modulus
of a zero-free Hardy function can grow at most on the scale $2^j$.
The weighted norm forces growth at least $4^j$ up to an additive constant
(Lemma~\ref{lem:no-zero-free}). At the same time $\sum_j(1-r_j)<\infty$,
so a Blaschke product can vanish at all the samples.

The norm combines the Hardy norm with the weighted square sum of the evaluations.
It is the graph norm of the map
$h\mapsto(\sqrt{w_j}h(r_j))_{j\ge1}$ from its domain in $H^2$ to $\ell^2$.
The inner product is linear in its first variable. Write $A=M_z$
for multiplication by $z$ on this space, and let
\begin{equation}\label{eq:model-blaschke}
 B(z)=\prod_{j\ge1}\frac{r_j-z}{1-r_jz}.
\end{equation}

\begin{proposition}[Properties of the weighted model]\label{prop:model-properties}
The space $\Hh$ is a separable infinite-dimensional Hilbert space.
For every $\mu\in\D$, evaluation at $\mu$ is a nonzero continuous
functional, whose norm
\[
 e(\mu):=\sup_{\|h\|_{\Hh}\le1}|h(\mu)|
\]
satisfies
\[
 0<e(\mu)\le(1-|\mu|^2)^{-1/2}
           \le(1-|\mu|)^{-1/2},\qquad e(r_j)\le e^{-4^j}.
\]
If $h(a)=0$ with $a\in\D$, then $h/(z-a)\in\Hh$, and division is bounded
on the closed subspace $\{h\in\Hh:h(a)=0\}$. It also depends locally
holomorphically on the parameter. More precisely, if $\mu\mapsto h_\mu\in\Hh$ is
holomorphic and $h_\mu(\mu)=0$, then
$\mu\mapsto h_\mu/(z-\mu)\in\Hh$ is holomorphic.

The multiplier $A$ satisfies
\[
 \tfrac12\|h\|_{\Hh}\le\|Ah\|_{\Hh}\le\|h\|_{\Hh}.
\]
For $a\in\D$, $A-a$ is injective with
\[
 \Ran(A-a)=\{h\in\Hh:h(a)=0\},
\]
and is Fredholm of index $-1$. For every integer $d\ge1$,
\begin{equation}\label{eq:model-powers}
 \sigma(A^d)=\overline\D,\qquad
 \sigma_g(A^d)=\mathbb T,\qquad
 \Rinf(A^d)=\{0\},
\end{equation}
and
\begin{equation}\label{eq:model-jets}
 \Ran A^d
 =\{h\in\Hh:h^{(j)}(0)=0,\ 0\le j<d\},
 \qquad \operatorname{codim}\Ran A^d=d.
\end{equation}
\end{proposition}
\begin{proof}
The graph of
$h\mapsto(e^{4^j}h(r_j))_{j\ge1}$ in $H^2\oplus\ell^2$ is closed.
Indeed, if both graph coordinates converge, continuity of each Hardy
evaluation identifies the limit of the second coordinate with the
weighted samples of the first. Its graph norm is the displayed norm
of $\Hh$, proving completeness and separability.
Cauchy--Schwarz applied to the Taylor coefficients of $h\in H^2$ gives
\[
 |h(\mu)|\le(1-|\mu|^2)^{-1/2}\|h\|_{H^2}
           \le(1-|\mu|^2)^{-1/2}\|h\|_{\Hh}.
\]
At a node, the single weighted term gives
$|h(r_j)|\le e^{-4^j}\|h\|_{\Hh}$.

Since $\sum_j(1-r_j)=1$, \eqref{eq:model-blaschke} is a Blaschke product
with simple zeros exactly $r_j$. Moreover
$B(0)=\prod_jr_j>0$, since $-\log r_j\le2(1-r_j)$.
The inclusion $BH^2\subseteq\Hh$ is isometric because every sample vanishes and
multiplication by the inner function $B$ is an isometry on $H^2$.
Thus $\Hh$ is infinite-dimensional.

We verify division first in $H^2$. If $V$ denotes the ordinary backward
shift, then
\[
 \frac{h(z)-h(a)}{z-a}
   =\sum_{n\ge0}a^nV^{n+1}h
\]
in $H^2$, with norm at most $(1-|a|)^{-1}\|h\|_{H^2}$.
For $h(a)=0$, this proves that $h/(z-a)\in H^2$.
For the weighted samples, $r_j-a\to1-a\ne0$, so the quotients
$h(r_j)/(r_j-a)$ have square-summable weighted values away from a
possible node $r_j=a$. At that one node the removable value is $h'(a)$,
which is finite. Hence $h/(z-a)\in\Hh$.

If $a$ is not a node, $B(a)\ne0$ witnesses nonzero evaluation at $a$.
If $a=r_j$, the function $B/(z-r_j)$ belongs to $\Hh$ by division and
has value $B'(r_j)\ne0$ at that node. Thus all evaluations are nonzero.
Multiplication by $z$ preserves $\Hh$ and, because $1/2\le r_j<1$ and
$\|zh\|_{H^2}=\|h\|_{H^2}$, satisfies the displayed two-sided estimate.
The multiplier $A-a$ is injective, and the division property proves its
range is exactly the kernel of the nonzero continuous evaluation at $a$.
This range is closed of codimension one. The bounded inverse theorem
gives bounded division on it. Extending the inverse of $a-A$ by zero
on the orthogonal complement of its range gives a bounded left inverse.
Injectivity and codimension one give the stated Fredholm index.

For local analytic division, fix $a\in\D$ and a bounded left inverse
$L_a$ of $a-A$. Formula \eqref{eq:local-left-inverse} gives a
holomorphic left inverse $L(\mu)$ of $\mu-A$ near $a$.
If $h_\mu(\mu)=0$, then $h_\mu\in\Ran(\mu-A)$, so uniqueness of the
division gives
\[
 \frac{h_\mu}{z-\mu}=-L(\mu)h_\mu.
\]
The right side is a holomorphic $\Hh$-valued function.

Repeated division at zero proves the range identity in
\eqref{eq:model-jets}. The first $d$ derivative evaluations at zero are
continuous, since $\Hh$ embeds continuously into $H^2$. Their values
on $B,zB,\ldots,z^{d-1}B$ form a triangular matrix with nonzero diagonal
$j!B(0)$, $0\le j<d$. Thus the map
$h\mapsto(h(0),h'(0),\ldots,h^{(d-1)}(0))$ is onto $\C^d$, proving the
codimension formula. A function in every range has every Taylor
coefficient zero, hence vanishes identically. Cofinality of multiples
of $d$ then gives $\Rinf(A^d)=\{0\}$.

For $|\lambda|<1$, the roots $a_1,\ldots,a_d$ of $z^d-\lambda$,
listed with multiplicity, all lie in $\D$. Each $A-a_i$ is bounded
below, so their product $A^d-\lambda$ is bounded below. Its range
is contained in the proper range of $A-a_1$, so it is not surjective.
It has a local analytic left inverse by \eqref{eq:local-left-inverse},
applied to $A^d$.
For $|\lambda|=1$, choose $\alpha\in\mathbb T$ with $\alpha^d=\lambda$.
The unit vectors
\[
 x_n(z)=B(z)n^{-1/2}\sum_{j=0}^{n-1}\alpha^{-j}z^j
\]
satisfy $\|(A-\alpha)x_n\|_{\Hh}=\sqrt{2/n}$. Factoring the difference
of powers and using $\|A\|\le1$ gives
\[
 \|(A^d-\lambda)x_n\|_{\Hh}
 \le d\|(A-\alpha)x_n\|_{\Hh}\longrightarrow0.
\]
The analytic multiplier $A^d-\lambda$ is injective, so its range is
not closed. Finally, for $|\lambda|>1$, its inverse is given by the
Neumann series because $\|A^d\|\le1$. These three cases prove both
spectral equalities in \eqref{eq:model-powers}.
\end{proof}

\begin{corollary}[The weighted model extended by zero]\label{cor:TA}
Let $T=A\oplus0_{\C^k}$ on $\Hh\oplus\C^k$, where $k\ge1$.
Then $T$ is quasi-Fredholm of exact degree one,
$\delta(T)=r(T)=1$ and $\Rinf(T)=\{0\}$. Moreover
\[
 \sup\{1/r(S):TST=T\}=1=\delta(T).
\]
In particular, Problem~2 holds for $T$.
\end{corollary}
\begin{proof}
The regular block $A$ is bounded below, and the zero block has nilpotent
degree one. The kernel $\{0\}\oplus\C^k$ is not contained in the range,
so the degree is exactly one. Proposition~\ref{prop:model-properties}
and the Kato-plus-zero decomposition give
$\sigma_g(T)=\mathbb T\cup\{0\}$, $\delta(T)=r(T)=1$ and
$\Rinf(T)=\{0\}$. Hence $\mathcal R_1=\mathcal I_1$.
Proposition~\ref{prop:finiteN} gives $r(S)\ge r(T)^{-1}=1$ for every
inner inverse, so the reciprocal supremum is at most one. Since
$\mathcal R_1=\mathcal I_1$, Corollary~\ref{cor:lower} makes it at
least $\delta(T)=1$.
\end{proof}

The reciprocal supremum is now known. To study attainment after adding
zero directions, we first locate the exterior spectrum before adding any.

\subsection{Left inverses and their exterior spectrum}
For a holomorphic function $f$ on $\D$, write $Z(f)$ for its set of
zeros in $\D$. Here and below, exterior spectral points lie outside
the closed unit disc.
Every bounded left inverse of $A$ has the form
\begin{equation}\label{eq:scalar-left-inverse}
 S_fh=\frac{h-h(0)f}{z},
 \qquad f\in\Hh,\quad f(0)=1.
\end{equation}
Indeed, if $LA=I$, then $I-AL$ is a projection onto $\Ker L$ along
$\Ran A$, and $\Ker L$ has dimension one. Its normalized generator
can be chosen as $f=(I-AL)(B/B(0))$, whose value at zero is one.
For every $h\in\Hh$, it follows that
$(I-AL)h=h(0)f$, giving \eqref{eq:scalar-left-inverse}.
Conversely, bounded evaluation and bounded division at zero show that
$S_f$ is bounded, and direct substitution gives $S_f A=I$.

\begin{lemma}[No zero-free functions]\label{lem:no-zero-free}
Every nonzero member of $\Hh$ has infinitely many distinct zeros in $\D$.
Consequently every bounded left inverse $S_f$ of $A$ satisfies
$r(S_f)>1$.
\end{lemma}
\begin{proof}
Suppose $g\in\Hh$ is nonzero and zero-free. Then $u=\log|g|$ is harmonic. For each $R<1$, mean value and $\log^+t\le t^2$ give
\[
\int u^-(Re^{it})\,\frac{dt}{2\pi}
=\int u^+(Re^{it})\,\frac{dt}{2\pi}-\log|g(0)|
\le M,
\quad M=\|g\|_{H^2}^2+|\log|g(0)||.
\]
The Poisson formula on the radius-$R$ disc yields
\[
u(r)\ge-\frac{R+r}{R-r}M,\qquad 0\le r<R.
\]
Letting $R\uparrow1$ and taking $r=r_k=1-2^{-k}$ gives
\[
\log|g(r_k)|\ge-(2^{k+1}-1)M.
\]
But the graph norm gives
\[
\log|g(r_k)|\le\log\|g\|_{\Hh}-4^k,
\]
a contradiction for large $k$.

If a nonzero member of $\Hh$ had only finitely many distinct zeros,
their finite multiplicities could all be divided out using the division
property. The resulting nonzero, zero-free member would contradict
the preceding argument.

For a left inverse $S_f$, the first part gives a zero $a$ of $f$.
The normalization $f(0)=1$ ensures $a\ne0$. The division property
places the nonzero function $f/(z-a)$ in $\Hh$, and
\eqref{eq:scalar-left-inverse} gives
$S_f(f/(z-a))=a^{-1}f/(z-a)$. Hence $r(S_f)>1$.
\end{proof}

For $|\lambda|>1$, the identity
\[
(S_f-\lambda)A=I-\lambda A
=-\lambda(A-\lambda^{-1})
\]
and the Fredholm product and index rules imply that $S_f-\lambda$ is Fredholm of index zero. We use the Fredholm facts in \cite[\S16]{Muller}. If $\mu=\lambda^{-1}$, its kernel equation is
\[
g(1-\lambda z)=g(0)f.
\]
It is injective, hence invertible, when $f(\mu)\ne0$. If $f(a)=0$, then $a\ne0$ and
\[
\Ker(S_f-a^{-1})=\C h_a,\qquad h_a:=\frac{f}{z-a},
\qquad
\Ran(S_f-a^{-1})=\{g:g(a)=0\}.
\]
The kernel is one-dimensional even at a multiple zero of $f$. The range inclusion follows by evaluation at $a$, and equality follows from its codimension one. In particular the exterior eigenvalues are the reciprocals of the zeros of $f$, and $r(S_f)=1/\dist(0,Z(f))>1$.

\subsection{A similarity decomposition for powers}\label{pow:sec:preliminaries}
Lemma~\ref{pow:lem:similarity} represents $A^m$, by a bounded similarity,
on one weighted graph space and $m-1$ copies of $H^2(\D)$. These
direct-sum components will be called the weighted and ordinary Hardy
coordinates, respectively. We first establish the analytic facts
needed for this representation and for the determinant estimate below.

\begin{lemma}[Separation of the nodes for a fixed power]\label{pow:lem:nodes}
For each fixed integer $m\ge1$, put $s_j=r_j^m$. Then
\[
 s_1=2^{-m},\qquad
 2^{-j}\le1-s_j\le m2^{-j},\qquad
 \sum_{j\ge1}(1-s_j)\le m.
\]
There are constants $0<\theta_m<1$ and $\delta_m>0$ such that
\begin{equation}\label{pow:eq:separation}
 1-s_{j+1}\le\theta_m(1-s_j),\qquad
 \prod_{i\ne j}\frac{|s_i-s_j|}{1-s_is_j}\ge\delta_m
 \quad(j\ge1).
\end{equation}
The Blaschke products
\[
 \mathcal B_m(w)=\prod_{j\ge1}\frac{s_j-w}{1-s_jw},
 \qquad
 \mathcal B_{m,n}(w)=\prod_{j=1}^n\frac{s_j-w}{1-s_jw}
\]
satisfy $\mathcal B_m(0)>0$ and
\begin{equation}\label{pow:eq:derivatives}
 |\mathcal B_m'(s_j)|\ge\frac{\delta_m}{1-s_j^2},
 \qquad
 |\mathcal B_{m,n}'(s_j)|\ge\frac{\delta_m}{1-s_j^2}
 \quad(j\le n).
\end{equation}
\end{lemma}
\begin{proof}
The first bounds follow from
$1-r_j\le1-r_j^m\le m(1-r_j)$. Define
\[
 \vartheta_m(t)=\frac{1-(1-t/2)^m}{1-(1-t)^m}
 \quad(0<t\le1/2),\qquad \vartheta_m(0)=\frac12.
\]
This function is continuous and strictly below one on $[0,1/2]$,
so its maximum $\theta_m$ lies in $(0,1)$. Substituting $t=2^{-j}$
gives the first inequality in \eqref{pow:eq:separation}.
If $i<j$ and $d_i=1-s_i$, then $d_j\le\theta_m^{j-i}d_i$ and
\[
 \frac{s_j-s_i}{1-s_is_j}
 =\frac{d_i-d_j}{d_i+d_j-d_id_j}
 \ge\frac{1-\theta_m^{j-i}}{1+\theta_m^{j-i}}.
\]
Thus one may take
\[
 \delta_m=\prod_{n\ge1}
 \left(\frac{1-\theta_m^n}{1+\theta_m^n}\right)^2>0;
\]
positivity follows because the logarithms of the factors are absolutely
summable.
The same lower bound holds when some factors are omitted.
The summability of $1-s_j$ gives the Blaschke product, and
$\prod_j s_j=(\prod_jr_j)^m>0$. Differentiating its vanishing
factor at $s_j$ gives
\[
 |\mathcal B_m'(s_j)|
 =\frac1{1-s_j^2}\prod_{i\ne j}\frac{|s_i-s_j|}{1-s_is_j}.
\]
The finite-product formula is identical, proving
\eqref{pow:eq:derivatives}.
\end{proof}

The graph space and multiplier with the original weights $w_j=e^{2\cdot4^j}$ are
\begin{equation}\label{pow:eq:space}
 \begin{split}
 \mathcal K_m&=\left\{g\in H^2(\D):
       \sum_{j\ge1}w_j|g(s_j)|^2<\infty\right\},\\
 \norm g_{\mathcal K_m}^2
   &=\norm g_{H^2}^2+\sum_{j\ge1}w_j|g(s_j)|^2,
 \qquad C_m=M_w\big|_{\mathcal K_m}.
 \end{split}
\end{equation}
Thus $\mathcal K_1=\Hh$ and $C_1=A$, after renaming the variable.

\begin{lemma}[Properties of the weighted graph spaces]\label{pow:lem:model}
The space $\mathcal K_m$ is a separable infinite-dimensional Hilbert
space. Its evaluation norms satisfy
\begin{equation}\label{pow:eq:evaluations}
 0<e_m(\mu):=\norm{\operatorname{ev}_\mu}_{\mathcal K_m^*}
 \le(1-|\mu|^2)^{-1/2},\qquad e_m(s_j)\le e^{-4^j}.
\end{equation}
Division by $w-a$ is bounded on $\{g\in\mathcal K_m:g(a)=0\}$.
If $\mu\mapsto g_\mu\in\mathcal K_m$ is holomorphic and
$g_\mu(\mu)=0$, then $\mu\mapsto g_\mu/(w-\mu)$ is holomorphic
with values in $\mathcal K_m$.
Moreover,
\[
 2^{-m}\norm g_{\mathcal K_m}
 \le\norm{C_mg}_{\mathcal K_m}\le\norm g_{\mathcal K_m},
 \qquad
 \Ran(C_m-a)=\{g\in\mathcal K_m:g(a)=0\}\quad(a\in\D).
\]
For $a\in\D$, $C_m-a$ is injective and Fredholm of index $-1$.
Its spectrum and Fredholm essential spectrum are
\[
 \sigma(C_m)=\overline\D,\qquad
 \sigma_{\mathrm e}(C_m)=\mathbb T;
 \quad\text{in particular }r(C_m)=1.
\]
\end{lemma}
\begin{proof}
As in Proposition~\ref{prop:model-properties}, componentwise
continuity of Hardy evaluation makes the sampling graph in
$H^2\oplus\ell^2$ closed. This gives completeness and separability.
The subspace $\mathcal B_mH^2$ embeds isometrically in
$\mathcal K_m$, proving infinite dimension. The Hardy evaluation
bound and a single term of the sampling norm give
\eqref{pow:eq:evaluations}, except for strict positivity.

If $g(a)=0$, ordinary Hardy division gives $g/(w-a)\in H^2$.
Since $s_j-a\to1-a\ne0$, its weighted samples are square summable
away from a possible node $s_j=a$. At that one node the removable
sample is $g'(a)$ and its fixed weight is finite. Hence the quotient
belongs to $\mathcal K_m$. Nonzero evaluation is witnessed by
$\mathcal B_m$ at a non-node and by $\mathcal B_m/(w-s_j)$ at
$s_j$, where its value is $\mathcal B_m'(s_j)\ne0$.

The two-sided multiplier bound follows from $s_j\ge2^{-m}$ and
$\norm{wg}_{H^2}=\norm g_{H^2}$. Multiplication by $w-a$ is
injective, and division identifies its range with the kernel of
the nonzero continuous evaluation at $a$. This range is closed
of codimension one. The bounded inverse theorem gives bounded
division, and the local left inverses in
\eqref{eq:local-left-inverse}, applied to $C_m$, give holomorphic
division by uniqueness of the quotient.

Every $a\in\D$ is therefore a spectral point with Fredholm index
$-1$, while $|a|>1$ is in the resolvent by the Neumann series.
For $\alpha\in\mathbb T$, the unit vectors
\[
 x_n(w)=\mathcal B_m(w)n^{-1/2}
              \sum_{\ell=0}^{n-1}\alpha^{-\ell}w^\ell
\]
have zero weighted samples and satisfy
$\norm{(C_m-\alpha)x_n}_{\mathcal K_m}=\sqrt{2/n}$.
The injective operator $C_m-\alpha$ thus has nonclosed range.
This proves both spectral assertions.
\end{proof}

\begin{lemma}[Similarity for powers]\label{pow:lem:similarity}
If $U$ is the ordinary unilateral shift on $H^2(\D)$, then
\begin{equation}\label{pow:eq:similarity}
 A^m\sim C_m\oplus U^{\oplus(m-1)}.
\end{equation}
The similarity acts between the graph space $\Hh$ and
$\mathcal K_m\oplus(H^2)^{m-1}$.
\end{lemma}
\begin{proof}
The ordinary Hardy space splits into $m$ coordinates according to the
residue of a Taylor exponent modulo $m$. At each sample the graph norm
sees just one linear combination of those coordinates. We seek an
invertible change of coordinates that puts this combination first
at every sample and commutes with the shift.

The Hardy coefficient decomposition
\[
 h(z)=\sum_{\ell=0}^{m-1}z^\ell h_\ell(z^m),
 \qquad
 \norm h_{H^2}^2=\sum_{\ell=0}^{m-1}\norm{h_\ell}_{H^2}^2
\]
defines a unitary map $\mathcal D_m:H^2\to(H^2)^m$ under which
multiplication by $z^m$ becomes multiplication by $w$ in each
coordinate. Its samples satisfy
$h(r_j)=\sum_{\ell=0}^{m-1}r_j^\ell h_\ell(s_j)$.

Let $\mathcal B_m^{[j]}$ denote $\mathcal B_m$ with its $j$-th
factor removed. The cardinal functions
\[
 L_j(w)=\frac{\mathcal B_m(w)}{\mathcal B_m'(s_j)(w-s_j)}
 =\frac{(1-s_j^2)\mathcal B_m^{[j]}(w)}
        {\mathcal B_m^{[j]}(s_j)(1-s_jw)}
\]
satisfy $L_j(s_i)=\delta_{ij}$ and, by
Lemma~\ref{pow:lem:nodes},
$\norm{L_j}_\infty\le(1+s_j)/\delta_m\le2/\delta_m$.
For $1\le\ell<m$ the series
\[
 b_\ell=1+\sum_{j\ge1}(r_j^\ell-1)L_j
\]
converges absolutely in $H^\infty(\D)$, the space of bounded holomorphic
functions with the supremum norm, since
$\sum_j|r_j^\ell-1|\le\ell\sum_j(1-r_j)=\ell$.
Thus $b_\ell(s_j)=r_j^\ell$ and
$\norm{b_\ell}_\infty\le1+2\ell/\delta_m$.

Define $\mathcal T_m$ on $(H^2)^m$ by
\[
 g_0=h_0+\sum_{\ell=1}^{m-1}b_\ell h_\ell,
 \qquad g_\ell=h_\ell\quad(1\le\ell<m).
\]
Its bounded inverse is
$h_0=g_0-\sum_{\ell=1}^{m-1}b_\ell g_\ell$,
$h_\ell=g_\ell$. Both operator norms are at most
\[
 \Gamma_m=1+\left(\sum_{\ell=1}^{m-1}
                         \norm{b_\ell}_\infty^2\right)^{1/2}.
\]
By construction $g_0(s_j)=h(r_j)$. Hence
$J_m=\mathcal T_m\mathcal D_m$ maps $\Hh$ into
$\mathcal K_m\oplus(H^2)^{m-1}$. Conversely, starting with any
vector in this direct sum, $\mathcal T_m^{-1}$ and
$\mathcal D_m^{-1}$ produce an $H^2$ function whose samples are
exactly $g_0(s_j)$. It therefore belongs to $\Hh$. Thus $J_m$ is
onto. The weighted terms of the two graph norms are identical,
while their Hardy terms are related by $\mathcal T_m$, so
\[
 \Gamma_m^{-1}\norm h_{\Hh}
 \le\norm{J_mh}_{\mathcal K_m\oplus(H^2)^{m-1}}
 \le\Gamma_m\norm h_{\Hh}.
\]
All entries of $\mathcal T_m$ are multipliers in $w$, and hence
commute with multiplication by $w$. This proves
$J_mA^mJ_m^{-1}=C_m\oplus U^{\oplus(m-1)}$.
For $m=1$ the sums are empty and $J_1=I$.
\end{proof}

\subsection{A divided-difference estimate in the graph norm}

The determinant in the next section will involve division by $w-\mu$
as $\mu$ approaches the boundary. Bounded division at each fixed point
does not control this limit. The following numerator allows us to
estimate a sample near $\mu$ by an ordinary Hardy derivative.
\begin{lemma}[Divided differences at powered nodes]\label{pow:lem:dd}\label{rp3:lem:dd}
For $h,u\in\mathcal K_m$ define
\[
 Q_{h,u}(\mu;w)
 =\frac{h(\mu)wu(w)-\mu u(\mu)h(w)}{\mu-w}.
\]
This is a holomorphic $\mathcal K_m$-valued function of $\mu\in\D$,
and there is a constant $\kappa_m$, depending only on $m$, such that
\begin{equation}\label{pow:eq:dd}
 \norm{Q_{h,u}(\mu)}_{\mathcal K_m}
 \le\kappa_m\norm h_{\mathcal K_m}\norm u_{\mathcal K_m}
                      (1-|\mu|)^{-3/2}.
\end{equation}
The values at the sampling nodes are understood by removable
continuation. For arbitrary $h,u\in H^2$, the same expression is
holomorphic with values in $H^2$ and satisfies
\begin{equation}\label{pow:eq:hardy-dd}
 \norm{Q_{h,u}(\mu)}_{H^2}
 \le2\norm h_{H^2}\norm u_{H^2}(1-|\mu|)^{-3/2}.
\end{equation}
\end{lemma}
\begin{proof}
Put $t=1-|\mu|$. Hardy evaluation and its derivative satisfy
\[
 |v(\xi)|\le\norm v_{H^2}(1-|\xi|)^{-1/2},\qquad
 |v'(\xi)|\le\sqrt2\norm v_{H^2}(1-|\xi|)^{-3/2}.
\]
The derivative estimate follows from
$\sum_{n\ge1}n^2|\xi|^{2n-2}
=(1+|\xi|^2)/(1-|\xi|^2)^3$.
The numerator defining $Q$ vanishes at $w=\mu$. Division in $H^2$
has norm at most $t^{-1}$ on the kernel of point evaluation at $\mu$,
by comparison of boundary norms using $|e^{i\theta}-\mu|\ge t$. The evaluation
bound applied to the numerator proves \eqref{pow:eq:hardy-dd}.
Membership and holomorphy follow from local holomorphic division,
in $H^2$ and, by Lemma~\ref{pow:lem:model}, in $\mathcal K_m$.

For the weighted estimate put
$H_*=\norm h_{\mathcal K_m}$, $U_*=\norm u_{\mathcal K_m}$,
$\widehat h_j=\sqrt{w_j}h(s_j)$ and
$\widehat u_j=\sqrt{w_j}u(s_j)$.
Choose $\varepsilon$, depending only on $m$, with
\[
 0<\varepsilon<\frac{1-\theta_m}{1+\theta_m},
 \qquad
 \frac{1+\varepsilon}{1-\varepsilon}<\frac1{\theta_m}.
\]
For the indices with $|\mu-s_j|\ge\varepsilon t$,
\[
 \sqrt{w_j}Q_{h,u}(\mu;s_j)
 =\frac{s_j\widehat u_jh(\mu)
              -\widehat h_j\mu u(\mu)}{\mu-s_j}.
\]
Their combined $\ell^2$ norm is at most
\[
 \frac1{\varepsilon t}
 \left(|h(\mu)|\norm{\widehat u}_2
       +|\mu u(\mu)|\norm{\widehat h}_2\right)
 \le2\varepsilon^{-1}H_*U_*t^{-3/2}.
\]
There is at most one remaining index since $|\mu-s_j|<\varepsilon t$
implies
$(1-\varepsilon)t<1-s_j<(1+\varepsilon)t$, whereas for two distinct
quantities $1-s_i$ and $1-s_j$, the ratio of the larger to the smaller
is at least $1/\theta_m$ by \eqref{pow:eq:separation}.

If a remaining index exists, define
\[
 H_j(\xi)=s_j\widehat u_jh(\xi)-\widehat h_j\xi u(\xi).
\]
Then $H_j(s_j)=0$. On the segment from $s_j$ to $\mu$,
$1-|\xi|\ge(1-\varepsilon)t$. Since
$|\widehat h_j|\le H_*$ and $|\widehat u_j|\le U_*$, the ordinary
Hardy bounds give
\[
 |H_j'(\xi)|\le D_\varepsilon H_*U_*t^{-3/2},\qquad
 D_\varepsilon=2\sqrt2(1-\varepsilon)^{-3/2}
                         +(1-\varepsilon)^{-1/2}.
\]
Integrating along the segment gives the same bound for
$H_j(\mu)/(\mu-s_j)$. At $\mu=s_j$ the removable value is
\[
 \sqrt{w_j}Q_{h,u}(s_j;s_j)
 =H_j'(s_j)
 =s_j\widehat u_jh'(s_j)
   -\widehat h_j\bigl(u(s_j)+s_ju'(s_j)\bigr).
\]
Thus only weighted values and ordinary Hardy derivatives occur.
No uniform weighted derivative estimate is needed. Combining the
Hardy norm, the far samples and the possible near sample proves
\eqref{pow:eq:dd}, for example with
\[
 \kappa_m=\left(4+4\varepsilon^{-2}+D_\varepsilon^2\right)^{1/2}.
\]
\end{proof}

\section{The determinant obstruction}\label{sec:mixed-obstruction}
For the mixed weighted and ordinary Hardy model below, we associate
to each bounded inner inverse a holomorphic determinant on the open
unit disc. Its zeros are exactly the reciprocals of the exterior
eigenvalues, and the inverse has radius one exactly when the
determinant is zero-free. The weighted evaluation estimates force
infinitely many zeros whenever there are fewer added zero directions
than weighted coordinates. The argument allows arbitrary bounded
mixing among all coordinates and, through the preceding similarity
decomposition, covers finite copies of the model and its positive
powers.

\subsection{All inner inverses and a holomorphic determinant}
Fix finite integers $m,q\ge1$ and $p,k\ge0$, and put $n=q+p$.
With the spaces and multipliers of Lemma~\ref{pow:lem:model}, set
\begin{equation}\label{mix:eq:operators}
\begin{split}
 E=E_{m,q,p}&=\mathcal K_m^{\oplus q}\oplus(H^2)^{\oplus p},\qquad
 \mathsf M=\mathsf M_{m,q,p}=C_m^{\oplus q}\oplus U^{\oplus p},\\
 \mathsf B_{m,q,p,k}&=\mathsf M\oplus0_{\C^k},
\end{split}
\end{equation}
where $U$ is the ordinary unilateral shift.  Thus $\mathsf M$ acts by
multiplication by the coordinate variable on every component of $E$.
For the component spaces write
\[
 X_i=\begin{cases}
       \mathcal K_m,&1\le i\le q,\\
       H^2,&q<i\le n.
     \end{cases}
\]
Evaluation at every $a\in\D$ maps $E$ onto $\C^n$, and
\[
 \Ran(\mathsf M-a)=\{x\in E:x(a)=0\}.
\]
Indeed, the division property holds in each component space, and a common
scalar member of $\mathcal K_m\subset H^2$ that is nonzero at $a$
witnesses surjectivity of vector evaluation.  Division on this range
is bounded and depends locally holomorphically on the parameter.

For $m=1$ and $p=0$, \eqref{mix:eq:operators} is the original
$A^{\oplus q}\oplus0_{\C^k}$ model.  Lemma~\ref{pow:lem:similarity}
also gives
\begin{equation}\label{mix:eq:powered-identification}
 (A^m)^{\oplus q}\oplus0_{\C^k}
 \sim\mathsf B_{m,q,q(m-1),k}.
\end{equation}
We keep $p$ independent in the argument below.

Every bounded left inverse of $\mathsf M$ is determined by an $n\times n$
matrix $F$ satisfying
\[
 F_{ij}\in X_i\quad(1\le i,j\le n),\qquad F(0)=I_n,
\]
through the formula
\begin{equation}\label{rp3:eq:LF}
 L_Fx=\frac{x-F(z)x(0)}{z}.
\end{equation}
To prove this, suppose $L\mathsf M=I$.  Then $P_0=I-\mathsf M L$ is a bounded
projection with
\[
 \Ker P_0=\Ran\mathsf M=\{x:x(0)=0\},\qquad (P_0x)(0)=x(0).
\]
Choose $f_0\in\mathcal K_m$ with $f_0(0)=1$ and define
$J_0:\C^n\to E$ by $J_0c=f_0c$.  Since
$x-J_0x(0)\in\Ker P_0$, we have
\[
 P_0x=P_0J_0x(0)=F(z)x(0),\qquad F=P_0J_0.
\]
Each column of $F$ is a member of $E$, which is exactly the stated
condition that the entries in row $i$ belong to $X_i$.  Conversely, the conditions $F_{ij}\in X_i$ and $F(0)=I_n$ make
$x\mapsto x-F(z)x(0)$ bounded into the closed subspace
$\{x\in E:x(0)=0\}$.  Bounded division proves that \eqref{rp3:eq:LF} defines a
bounded operator, and $L_F\mathsf M=I$.  The columns of $F$ act only on
constant vectors. No multiplier assumption on their entries is used.

Injectivity of $\mathsf M$ makes the upper-left inner equation
$\mathsf M L\mathsf M=\mathsf M$ equivalent to $L\mathsf M=I$.
Consequently every bounded inner inverse of
$\mathsf B_{m,q,p,k}$ has the form
\begin{equation}\label{rp3:eq:G}
 G=\begin{pmatrix}L_F&\mathcal U\\V&B_0\end{pmatrix},
 \qquad
 \mathcal U:\C^k\longrightarrow E,\quad
 V:E\longrightarrow\C^k,\quad B_0\in M_k(\C),
\end{equation}
where the three latter blocks are arbitrary.  Write $\mathcal U(z)$
for the $n\times k$ matrix of the column functions of $\mathcal U$.
Its entries in row $i$ belong to $X_i$.  When $k=0$, the finite row
and column blocks are absent.  This description allows arbitrary
mixing among all weighted, ordinary Hardy, and added coordinates.

The matrix below records the compatibility conditions for
$(G-\mu^{-1})(x,\tau)=0$, where $0\ne\mu\in\D$.
The upper equation expresses $x$ in terms of
$c=x(0)\in\C^n$ and $\tau\in\C^k$.
Removability at $z=\mu$ gives $n$ scalar equations, and the lower
block gives $k$ more. We use divided differences with a common
scalar auxiliary function, chosen locally to be nonzero at $\mu$,
to express these conditions without inverting $F(\mu)$.
This keeps the parameters at which $F(\mu)$ is singular in the argument.

For a scalar $h\in\mathcal K_m$, define entrywise
\begin{align}
 R_{h,F}(\mu;z)
 &=\frac{h(\mu)F(z)-h(z)F(\mu)}{\mu-z},
       \label{rp3:eq:Raux}\\
 Q_{h,\mathcal U}(\mu;z)
 &=\frac{h(\mu)z\mathcal U(z)-\mu h(z)\mathcal U(\mu)}{\mu-z}.
       \label{rp3:eq:Qaux}
\end{align}
Since $h$ belongs to every $X_i$, each numerator in row $i$ belongs to $X_i$ and vanishes at $z=\mu$.  Division
therefore puts each column of these matrices in $E$.  These columns
depend holomorphically on $\mu$ in the norm of $E$.  Locally, this
follows by applying the analytic left inverse of $\mu-\mathsf M$ to the
holomorphic numerator, as in Lemma~\ref{pow:lem:model}.  In
particular, this includes $\mu=s_j$.

On a neighborhood where $h(\mu)\ne0$, put
\begin{equation}\label{rp3:eq:Kh}
 K_h(\mu)=
 \begin{pmatrix}
  F(\mu)&-\mu\mathcal U(\mu)\\
  \mu^2VR_{h,F}(\mu)&
  \mu h(\mu)B_0-h(\mu)I_k-\mu^2VQ_{h,\mathcal U}(\mu)
 \end{pmatrix},
\end{equation}
where $V$ is applied to each column, and define
\begin{equation}\label{rp3:eq:Phi}
 \Psi_G(\mu)=\frac{\det K_h(\mu)}{h(\mu)^k}.
\end{equation}
Each of the last $k$ equations was multiplied by $h(\mu)$ to clear a
denominator. The first $n$ equations express removability and require no
such factor. This accounts for the exponent $k$ in \eqref{rp3:eq:Phi}.
For $k=0$, the definition is simply $\Psi_G=\det F$.
We call $\Psi_G$ the characteristic determinant of $G$ for this model.
We use its zero set only. We make no identification of orders of zeros
with algebraic multiplicities.

\begin{proposition}[Characteristic determinant in mixed coordinates]
\label{rp3:prop:criterion}
For every inner inverse \eqref{rp3:eq:G}, the local functions in
\eqref{rp3:eq:Phi} are independent of the auxiliary choice of $h$
and define one holomorphic function on $\D$, with
\begin{equation}\label{rp3:eq:Phi0}
 \Psi_G(0)=(-1)^k.
\end{equation}
For every $0\ne\mu\in\D$,
\[
 \Psi_G(\mu)=0\quad\Longleftrightarrow\quad\mu^{-1}\in\sigma(G),
\]
and every such exterior spectral point is an eigenvalue.
Moreover $r(G)\ge1$, so $r(G)=1$ exactly when $\Psi_G$ is zero-free.
\end{proposition}
\begin{proof}
Suppose first that $\mu\ne0$ and $F(\mu)$ is invertible.  Direct
solution of the left-inverse equation gives, for every $y\in E$,
\[
 (L_F-\mu^{-1})^{-1}y
 =\frac{\mu}{\mu-z}
   \bigl[zy(z)-\mu F(z)F(\mu)^{-1}y(\mu)\bigr].
\]
In each row, the numerator belongs to the correct coordinate space
and vanishes at $\mu$.  Bounded evaluation and division justify the
formula as a bounded inverse on all of $E$.
On a patch where $h(\mu)\ne0$, cancelling the terms containing $h(z)$ gives
\begin{align*}
 &Q_{h,\mathcal U}(\mu;z)
   -\mu R_{h,F}(\mu;z)F(\mu)^{-1}\mathcal U(\mu)\\
 &\qquad=\frac{h(\mu)}{\mu-z}
   \bigl[z\mathcal U(z)-\mu F(z)F(\mu)^{-1}\mathcal U(\mu)\bigr]\\
 &\qquad=\frac{h(\mu)}{\mu}
   \bigl[(L_F-\mu^{-1})^{-1}\mathcal U\bigr](z).
\end{align*}
The quotients at $z=\mu$ have their removable values.
The lower Schur block in \eqref{rp3:eq:Kh} is therefore
\[
 \mu h(\mu)\left[B_0-\mu^{-1}I_k
       -V(L_F-\mu^{-1})^{-1}\mathcal U\right].
\]
Taking determinants yields
\begin{equation}\label{rp3:eq:schur-general}
 \frac{\det K_h(\mu)}{h(\mu)^k}
 =\det F(\mu)\,\mu^k
   \det\!\left[B_0-\mu^{-1}I_k
       -V(L_F-\mu^{-1})^{-1}\mathcal U\right].
\end{equation}
For $k=0$, the last determinant is understood to be one.

The right side is independent of $h$.  Since $\det F(0)=1$, the
zeros of $\det F$ are discrete.  Every evaluation on $\mathcal K_m$
is nonzero, so near each parameter one can choose a fixed auxiliary
$h$ that does not vanish there.  On any overlap of two such
neighborhoods, the two holomorphic quotients agree away from the
discrete exceptional set $\{0\}\cup\{\det F=0\}$ by
\eqref{rp3:eq:schur-general}, and hence agree everywhere by the
identity theorem.  They therefore define one holomorphic $\Psi_G$
on $\D$, including at parameters $\mu$ for which $F(\mu)$ is singular.
Taking $h(0)\ne0$,
the block matrix at zero gives \eqref{rp3:eq:Phi0}.

To treat singular $F(\mu)$ directly, fix $\mu\ne0$, choose
$h(\mu)\ne0$, and write $c=x(0)$.  The upper equation in
$(G-\mu^{-1})(x,\tau)=0$ is equivalent to
\begin{equation}\label{rp3:eq:kernel-reduction}
 x(z)=\frac{\mu[F(z)c-z\mathcal U(z)\tau]}{\mu-z},
 \qquad F(\mu)c-\mu\mathcal U(\mu)\tau=0.
\end{equation}
The second condition is precisely removability at $\mu$.  Under
this condition,
\[
 x=\frac{\mu}{h(\mu)}
       \bigl[R_{h,F}(\mu)c-Q_{h,\mathcal U}(\mu)\tau\bigr]
       \in E,
 \qquad x(0)=c.
\]
Multiplication of the lower eigenvector equation by $\mu h(\mu)$
gives exactly the bottom rows of $K_h(\mu)(c,\tau)=0$.
Conversely, each nonzero vector in this finite-dimensional kernel produces
an eigenvector by the displayed formula.  The correspondence is
injective because $(x,\tau)=0$ implies $\tau=0$ and $c=x(0)=0$.
This proves the eigenvalue criterion without an invertibility or
rank assumption on $F(\mu)$.

To identify all exterior spectral points, evaluation and division
also give
\begin{align}
 \Ker(L_F-\mu^{-1})
 &=\left\{\frac{\mu F(z)c}{\mu-z}:c\in\Ker F(\mu)\right\},
       \label{rp3:eq:ker}\\
 \Ran(L_F-\mu^{-1})
 &=\{y\in E:y(\mu)\in\Ran F(\mu)\}.
       \label{rp3:eq:ran}
\end{align}
For the reverse range inclusion, choose $c$ with
$F(\mu)c=-\mu y(\mu)$ and put
\[
 x(z)=\frac{\mu[F(z)c+zy(z)]}{\mu-z}.
\]
Division gives $x\in E$, its value at zero is $c$, and substitution
gives $(L_F-\mu^{-1})x=y$.  The kernel parametrization in
\eqref{rp3:eq:ker} is injective, again by evaluation at zero.
Since vector evaluation onto $\C^n$ is surjective, the range in
\eqref{rp3:eq:ran} is closed and
\[
 \dim\Ker(L_F-\mu^{-1})
 =\operatorname{codim}\Ran(L_F-\mu^{-1})
 =\dim\Ker F(\mu).
\]
Thus $L_F-\mu^{-1}$ is Fredholm of index zero.  Appending the
finite block and adding the finite-rank off-diagonal blocks
preserves that index.  Noninvertibility of $G-\mu^{-1}$ is
therefore equivalent to a nontrivial kernel, completing the
spectral criterion.

Finally,
\[
 G\mathsf B_{m,q,p,k}-I
 =\begin{pmatrix}0&0\\V\mathsf M&-I_k\end{pmatrix}
\]
has finite rank.  In the Calkin algebra, $x=\pi(G)$ and
$y=\pi(\mathsf B_{m,q,p,k})$ satisfy $xy=1$, hence
$x^\ell y^\ell=1$ for every $\ell\ge1$.  Taking norms, $\ell$th
roots, and limits gives
\[
 1\le r(x)r(y)
   \le r(G)r(\mathsf B_{m,q,p,k})=r(G).
\]
Here $r(\mathsf B_{m,q,p,k})=1$ follows from
Lemma~\ref{pow:lem:model} and the spectrum of the ordinary shift.
This proves the lower bound and the endpoint criterion.
\end{proof}

\subsection{Evaluation decay and zeros of the determinant}
\begin{lemma}[The remaining weighted evaluation factors]
\label{rp3:lem:Phi-bound}
For a fixed inner inverse $G$ in \eqref{rp3:eq:G}, there is a
constant $C_G\ge1$, allowed to depend on $m,q,p,k$ and the fixed
operator data, such that
\begin{equation}\label{rp3:eq:evaluation-bound}
 |\Psi_G(\mu)|
 \le C_G e_m(\mu)^{q-k}(1-|\mu|)^{-(p+3k)/2},
 \qquad \mu\in\D.
\end{equation}
In particular, if $k<q$, the same constant can be chosen so that
\begin{align}
 |\Psi_G(\mu)|
 &\le C_G(1-|\mu|)^{-(q+p+2k)/2},
       \label{rp3:eq:global-Phi}\\
 |\Psi_G(s_j)|
 &\le C_G2^{(p+3k)j/2}\exp\bigl(-(q-k)4^j\bigr),
       \qquad s_j=r_j^m.
       \label{rp3:eq:node-Phi}
\end{align}
\end{lemma}
\begin{proof}
The denominator in \eqref{rp3:eq:Phi} suggests choosing a unit vector
whose value at $\mu$ is as large as possible. The independence just
proved lets us make this choice separately at each $\mu$.

Put $t=1-|\mu|$.  Lemma~\ref{pow:lem:model} gives
\[
 0<e_m(\mu)\le t^{-1/2},\qquad e_m(s_j)\le e^{-4^j}.
\]
At each fixed $\mu$, let $k_\mu\in\mathcal K_m$ be the vector such that
$g(\mu)=\langle g,k_\mu\rangle_{\mathcal K_m}$ for every $g\in\mathcal K_m$.
Dividing $k_\mu$ by its norm gives the normalized reproducing kernel
$h_\mu\in\mathcal K_m$ with
\[
 \norm{h_\mu}_{\mathcal K_m}=1,\qquad
 h_\mu(\mu)=e_m(\mu).
\]
This pointwise choice is used only to estimate the already-defined,
$h$-independent holomorphic function $\Psi_G$.

The first $q$ top rows of $K_{h_\mu}(\mu)$ have Euclidean norms
bounded by fixed constants times $e_m(\mu)$.  The next $p$ top
rows have norms bounded by fixed constants times $t^{-1/2}$, by
ordinary Hardy evaluation.  These assertions use the fixed norms
of the entries of $F$ and $\mathcal U$ in the component spaces
associated with their rows.

Here $Q_{h,F}$ denotes the expression in \eqref{rp3:eq:Qaux} with
$F$ in place of $\mathcal U$. For a weighted row, Lemma~\ref{pow:lem:dd} gives the bound
\eqref{pow:eq:dd} for every entry of $Q_{h_\mu,\mathcal U}$.
For an ordinary Hardy row, the Hardy estimate in that lemma applies
because $\norm{h_\mu}_{H^2}\le1$.  Since the number of rows is
finite, every column of $Q_{h_\mu,\mathcal U}$, and similarly of
$Q_{h_\mu,F}$, has $E$ norm bounded by a fixed constant times
$t^{-3/2}$.  For the other divided difference, the exact identity
\begin{equation}\label{rp3:eq:RQ-identity}
 \mu^2R_{h,F}(\mu)
 =\mu Q_{h,F}(\mu)+\mu h(\mu)F
\end{equation}
has no division by $\mu$.  Together with
$|h_\mu(\mu)|\le t^{-1/2}$ and boundedness of $V$, it bounds
every bottom row of $K_{h_\mu}$ by a fixed constant times
$t^{-3/2}$.  All these constants are independent of $\mu$ and of
the selected unit vector $h_\mu$.

Hadamard's determinant inequality now supplies $q$ factors
$e_m(\mu)$ from the weighted top rows, $p$ factors $t^{-1/2}$
from the ordinary Hardy top rows, and $k$ factors $t^{-3/2}$ from
the bottom rows.  Division by
$h_\mu(\mu)^k=e_m(\mu)^k$ proves
\eqref{rp3:eq:evaluation-bound}.  If $k<q$, the bound
$e_m(\mu)\le t^{-1/2}$ gives \eqref{rp3:eq:global-Phi}.
At the nodes, $1-s_j\ge2^{-j}$ by Lemma~\ref{pow:lem:nodes},
so the sampling estimate gives \eqref{rp3:eq:node-Phi}.
\end{proof}

\begin{lemma}[Zero-free polynomial growth and radial values]
\label{rp3:lem:zero}
Let $\phi$ be holomorphic on $\D$, with $|\phi(0)|=1$, and suppose
\[
 |\phi(\mu)|\le C(1-|\mu|)^{-b}
\]
for some $C\ge1$ and $b\ge0$.  If $\phi$ is zero-free, then for
$t=1-r$, $0<r<1$,
\begin{equation}\label{rp3:eq:harnack}
 \log|\phi(r)|
 \ge-\frac4t\left(\log C+b\log\frac2t\right).
\end{equation}
In particular, for fixed $m\ge1$ and $s_j=r_j^m$, it cannot satisfy
\[
 |\phi(s_j)|\le C'2^{\alpha j}e^{-c4^j}
\]
for fixed $C'>0$, $\alpha\ge0$, $c>0$, and all sufficiently
large $j$.
\end{lemma}
\begin{proof}
If $\phi$ is zero-free, then $\psi=\log|\phi|$ is harmonic and
$\psi(0)=0$.  Its positive and negative parts therefore have
equal mean values on every circle.  With normalized angular
measure,
\[
 \int_0^{2\pi}\psi^+(Re^{i\theta})\frac{d\theta}{2\pi}
 =\int_0^{2\pi}\psi^-(Re^{i\theta})\frac{d\theta}{2\pi}
 \le\log C+b\log\frac1{1-R}.
\]
For $r<R<1$, the Poisson formula gives
\[
 \psi(r)\ge-\frac{R+r}{R-r}
                  \left(\log C+b\log\frac1{1-R}\right).
\]
Taking $R=(1+r)/2$ proves \eqref{rp3:eq:harnack}.  At $r=s_j$,
the inequality $1-s_j\ge2^{-j}$ makes the magnitude of the
displayed lower bound at most $O((j+1)2^j)$.  The proposed node
estimate instead gives
\[
 \log|\phi(s_j)|\le-c4^j+\alpha j\log2+\log C',
\]
which is incompatible with that lower bound for large $j$.
\end{proof}

\begin{proposition}[The obstruction in mixed coordinates]
\label{mix:prop:nonattainment}
If $k<q$, every bounded inner inverse of $\mathsf B_{m,q,p,k}$
has infinitely many distinct eigenvalues outside the closed unit
disc.  In particular, each such inverse has spectral radius
strictly greater than one.
\end{proposition}
\begin{proof}
Fix an inner inverse $G$.  Its determinant satisfies
\eqref{rp3:eq:Phi0}, \eqref{rp3:eq:global-Phi}, and
\eqref{rp3:eq:node-Phi}, with
\[
 b=\frac{q+p+2k}{2},\qquad
 \alpha=\frac{p+3k}{2},\qquad c=q-k>0.
\]
Suppose that $\Psi_G$ has only finitely many distinct zeros.
They are all nonzero and have finite multiplicities.  Let $P$
be the finite Blaschke product containing those zeros with their
full multiplicities, with $P=1$ if there are none.  Then
\[
 \phi=\frac{P(0)\Psi_G}{\Psi_G(0)P}
\]
is holomorphic, zero-free, and satisfies $\phi(0)=1$.
The finite product $P$ is bounded away from zero on an outer
annulus.  On the remaining compact disc the quotient is bounded
after removal of the zeros.  Hence $\phi$ retains polynomial
global growth and the rapid node bound for all sufficiently
large $j$, with constants depending on the fixed $G$ and $P$.
Lemma~\ref{rp3:lem:zero} gives a contradiction.  Thus $\Psi_G$
has infinitely many distinct nonzero zeros.  By
Proposition~\ref{rp3:prop:criterion}, their reciprocals are
distinct exterior eigenvalues of $G$.
\end{proof}

\subsection{The fixed essential spectrum}
\begin{corollary}\label{mix:cor:essential}

For every $m,q\ge1$, $p,k\ge0$, and every bounded inner inverse
$G$ of $\mathsf B_{m,q,p,k}$,
\[
 \sigma_{\mathrm e}(\mathsf B_{m,q,p,k})
 =\sigma_{\mathrm e}(G)=\mathbb T.
\]
Every exterior spectral point of $G$ is an isolated eigenvalue
of finite algebraic multiplicity.  Such points can accumulate
only on the unit circle.
\end{corollary}
\begin{proof}
Every translate of $\mathsf M$ by a point of $\D$ is Fredholm of index
$-n$, by Lemma~\ref{pow:lem:model} and the corresponding shift
property.  The finite block changes neither Fredholmness nor
index, so the same holds for $\mathsf B_{m,q,p,k}-\lambda$
throughout $\D$, including at zero.  Exterior translates are
invertible.  No translate at a point of $\mathbb T$ can be
Fredholm, since local constancy of the Fredholm index would
then equate the interior index $-n$ with the exterior index zero.
This proves $\sigma_{\mathrm e}(\mathsf B_{m,q,p,k})=\mathbb T$.

Since $\mathsf B_{m,q,p,k}$ is Fredholm, its Calkin image is
invertible.  The inner equation gives
\[
 \pi(G)=\pi(\mathsf B_{m,q,p,k})^{-1}.
\]
Inverse spectral mapping in the Calkin algebra therefore gives
$\sigma_{\mathrm e}(G)=\mathbb T$.

On the connected domain $\{|\lambda|>1\}$, the analytic family
$\lambda I-G$ is Fredholm of index zero and is invertible for
$|\lambda|>\norm G$.  The analytic Fredholm theorem
\cite[Theorem~3.3]{GHN} implies that the resolvent
$(\lambda I-G)^{-1}$ is meromorphic, with finite-rank coefficients
of negative degree in its Laurent expansions at poles. Consequently every exterior spectral point
is isolated and its Riesz projection, given by the residue of this
resolvent, has finite rank.  Its algebraic
multiplicity is therefore finite.  Finally, boundedness of $G$
and discreteness of its exterior spectrum leave the unit circle
as the only possible set of accumulation points.
\end{proof}

\section{How one zero direction restores attainment}\label{sec:rp1}
For $q=k=1$ the proof of Lemma~\ref{rp3:lem:Phi-bound} leaves no
factor of $e_m(\mu)$. This tells us where the obstruction disappears.
It remains to construct an inverse. We start with the original multiplier
$A$ and $T=A\oplus0_{\C}$. For a suitable left inverse of $A$ the
unwanted eigenvalues are precisely the reciprocals of the sampling nodes.
One extra row and column will move them all at once.

The determinant suggests a specific goal. It has value $-1$ at zero,
so we try to make it identically $-1$. First we explain why coupling
through finitely many evaluations cannot work. Then we solve finite
interpolation problems whose solutions converge in norm and satisfy
both inverse equations in the limit.

\subsection{The scalar spectral criterion}
Let $T=A\oplus0$ on $\Hh\oplus\C$. Since $A$ is injective, the inner inverses of $T$ are exactly
\[
S'=\begin{pmatrix}S_f&u\\v^*&s\end{pmatrix},\qquad
f,u,v\in\Hh,\quad f(0)=1,\quad s\in\C,\qquad
v^*x:=\langle x,v\rangle_{\Hh}.
\]
For $\mu\in\D$ define
\[
Q_\mu:=\frac{f(\mu)\,zu-\mu u(\mu)f}{\mu-z}\in\Hh,
\qquad
\Phi(\mu):=(s\mu-1)f(\mu)-\mu^2\langle Q_\mu,v\rangle_{\Hh}.
\]
The numerator is a holomorphic $\Hh$-valued function of $\mu$ and vanishes at $z=\mu$. Proposition~\ref{prop:model-properties} therefore gives $Q_\mu\in\Hh$ and its holomorphic dependence on $\mu$. Thus $\Phi$ is holomorphic on $\D$, with $Q_0=-u$ and $\Phi(0)=-1$.

\begin{proposition}[A zero-free-function criterion]\label{prop:Phi}
$r(S')=1$ if and only if $\Phi$ has no zeros in $\D$. Consequently Problem~3 holds for $A\oplus0_\C$ if and only if there exist $f,u,v\in\Hh$, $f(0)=1$, and $s\in\C$ with $\Phi$ zero-free on $\D$.
\end{proposition}

\begin{proof}
Proposition~\ref{rp3:prop:criterion} applies with $m=q=k=1$, $p=0$,
and $G=S'$. On the set where $f(\mu)\ne0$, the auxiliary
choice $h=f$ gives $R_{f,f}=0$, so
\eqref{rp3:eq:Kh}--\eqref{rp3:eq:Phi} give
\[
 \Psi_{S'}(\mu)
 =(s\mu-1)f(\mu)-\mu^2\langle Q_\mu,v\rangle_{\Hh}
 =\Phi(\mu).
\]
Both sides are holomorphic on $\D$, and $f(0)=1$, so the identity
theorem extends this equality across every zero of $f$, with any
multiplicity. Proposition~\ref{rp3:prop:criterion} gives
$r(S')\ge1$ and identifies all exterior spectral points by these
zeros. This proves the criterion, including the singular parameters.
\end{proof}

\begin{remark}[Finite combinations of reproducing kernels do not suffice]\label{rem:fail}
Let $v=\sum_{i=1}^mc_ik_{a_i}$, where $\langle g,k_a\rangle=g(a)$. Then $\langle Q_\mu,v\rangle=\sum_i\overline{c_i}Q_\mu(a_i)$ and
\[
p(\mu)\Phi(\mu)\in\Hh,\qquad p(\mu):=\prod_{i=1}^m(\mu-a_i),
\]
because
\[
(\mu-a)Q_\mu(a)=f(\mu)\,a u(a)-\mu u(\mu)f(a)
\]
is a polynomial combination of $f$ and $u$. The polynomial $p$ is not identically zero, and $\Phi(0)=-1$, so $p\Phi$ is a nonzero element of $\Hh$. It has infinitely many distinct zeros, whereas $p$ has finitely many. Hence $\Phi$ has infinitely many zeros in $\D$.

The reproducing kernels span a dense subspace of $\Hh$ because a function orthogonal to all of them vanishes at every point. Their failure to make $\Phi$ zero-free does not decide the general case. For fixed $f,u,s$, if $v_n\to v$ in $\Hh$, then for every compact $K\subset\D$,
\[
\sup_{\mu\in K}|\Phi_{v_n}(\mu)-\Phi_v(\mu)|
\le\left(\sup_{\mu\in K}|\mu|^2\|Q_\mu\|\right)\|v_n-v\|\longrightarrow0.
\]
If $\Phi_v$ were zero-free, its modulus would have a positive minimum on $K$, so eventually $\Phi_{v_n}$ would also be zero-free on $K$. The zeros of the approximants could therefore escape every fixed compact subset of $\D$. 
\end{remark}

\begin{remark}[The scalar Schur-complement quotient]\label{rem:schur}
Let $S_0=S_f\oplus s$. The off-diagonal operator $S'-S_0$ has rank at most two. Where $|\lambda|>1$, $\lambda\ne s$, and $f(1/\lambda)\ne0$, the scalar Schur-complement quotient is
\[
\Delta(\lambda)
:=\frac{s-\lambda-\langle(S_f-\lambda)^{-1}u,v\rangle}{s-\lambda}
=\frac{\Phi(1/\lambda)}{(s-\lambda)\lambda^{-1}f(1/\lambda)}.
\]
This expression extends meromorphically to $|\lambda|>1$, while $\Phi$ is holomorphic on $\D$. If $r(S')=1$, the factor $\Phi(1/\lambda)$ in the displayed numerator is zero-free on the exterior region by Proposition~\ref{prop:Phi}. A zero $a$ of $f$ of order $m$ therefore gives a pole at $a^{-1}$ of order $m$, or $m+1$ if $s=a^{-1}$. If $|s|>1$ and $f(1/s)\ne0$, there is also a simple pole at $s$.
\end{remark}

\subsection{Sampling coordinates and the backward-shift decomposition}\label{rp1:sec:sampling}
We can choose the kernel of $S_f$. Taking its generator to vanish
exactly at the sampling nodes makes all exterior eigenvalues explicit.
With $B$ as in \eqref{eq:model-blaschke}, choose
\begin{equation}\label{rp1:eq:B}
 \beta=B(0)=\prod_{k\ge1}r_k>0,\qquad f=B/\beta.
\end{equation}
We use $\ell^2=\ell^2(\N)$ in the sampling coordinates. The normalized
sampling map $\mathcal E$ and the interpolation map $X$ are
\begin{equation}\label{rp1:eq:EX}
 (\mathcal E g)_k=e^{4^k}g(r_k),\quad
 \ell_k(z)=\frac{B(z)}{B'(r_k)(z-r_k)},\quad
 Xa=\sum_{k\ge1}e^{-4^k}a_k\ell_k.
\end{equation}

For the separation estimates define
\begin{equation}\label{rp1:eq:Delta}
 \delta_*=\prod_{m\ge1}\left(\frac{1-2^{-m}}{1+2^{-m}}\right)^2>0.
\end{equation}
Indeed $\log((1-x)/(1+x))=-2\operatorname{arctanh}(x)\ge-\tfrac83x$ for $0\le x\le1/2$, so $\delta_*\ge e^{-16/3}$.

\begin{lemma}[Uniform separation and derivatives]\label{rp1:lem:separation}
For $k\ne j$,
\[
 \frac{|r_j-r_k|}{1-r_jr_k}
 =\frac{|2^{-j}-2^{-k}|}{2^{-j}+2^{-k}-2^{-(j+k)}}
 \ge\frac{1-2^{-|j-k|}}{1+2^{-|j-k|}}.
\]
Hence
\begin{equation}\label{rp1:eq:derivative}
 (1-r_k^2)|B'(r_k)|\ge\delta_*.
\end{equation}
The same estimate holds for every finite product $B_n=\prod_{j=1}^n(r_j-z)/(1-r_jz)$ and $k\le n$.
\end{lemma}
\begin{proof}
Removing the negative product term in the denominator makes the fraction smaller and gives the displayed lower bound. At a fixed $k$, at most two factors have each distance $m=|j-k|$. Multiplying, with omitted factors at most one, gives a lower bound by the two-sided infinite product $\delta_*$. Differentiating the factor with its zero at $r_k$ gives
\[
 |B'(r_k)|=\frac1{1-r_k^2}\prod_{j\ne k}\frac{|r_j-r_k|}{1-r_jr_k}.
\]
The finite version is identical with fewer factors.
\end{proof}

\begin{lemma}[A bounded right inverse to sampling]\label{rp1:lem:interpolation}
The maps $\mathcal E:\Hh\to\ell^2$ and $X:\ell^2\to\Hh$ in \eqref{rp1:eq:EX} are bounded, $\norm{\mathcal E}\le1$, and $\mathcal E X=I$. In addition,
\begin{equation}\label{rp1:eq:decomp}
 \Hh=BH^2\mathbin{\oplus_{\perp}}X\ell^2,
 \qquad \calJ(h,a)=Bh+Xa
\end{equation}
is a bounded isomorphism $H^2\oplus\ell^2\to\Hh$. It need not be unitary.
\end{lemma}
\begin{proof}
The inequality for $\mathcal E$ is the definition of the graph norm. The functions $\ell_k$ have sample values $\ell_k(r_j)=\delta_{kj}$. On the unit circle the inner factor has modulus one, whence
\begin{equation}\label{rp1:eq:ellnorm}
 \norm{\ell_k}_{H^2}
 =\frac1{|B'(r_k)|\sqrt{1-r_k^2}}
 \le\frac{\sqrt{1-r_k^2}}{\delta_*}.
\end{equation}
Indeed, if $B_{\ne k}$ denotes $B$ with its $k$th factor omitted, then
$B/(z-r_k)=-B_{\ne k}/(1-r_kz)$. In particular each $\ell_k$ lies in $\Hh$, with just one nonzero sample. Cauchy--Schwarz gives
\[
 \norm{\sum_{k\in F}e^{-4^k}a_k\ell_k}_{H^2}
 \le C_X\norm a_{\ell^2},\qquad
 C_X^2=\sum_{k\ge1}e^{-2\cdot4^k}\norm{\ell_k}_{H^2}^2<\infty.
\]
The sample part of the squared norm of this finite sum is exactly $\sum_{k\in F}|a_k|^2$. The same estimates on tails prove convergence in $\Hh$ and
\[
 \norm a_{\ell^2}\le\norm{Xa}_{\Hh}\le\sqrt{1+C_X^2}\norm a_{\ell^2},\qquad \mathcal E Xa=a.
\]
Each $\ell_k$ is orthogonal in $H^2$ to $BH^2$. Its inner product with $Bz^n$, $n\ge0$, is the integral of the boundary function $(z-r_k)^{-1}z^{-n}/B'(r_k)$. This integral is zero because the Laurent expansion has only strictly negative powers. The sample term in the inner product with $BH^2$ is zero, so the orthogonality holds in $\Hh$ too.

For $g\in\Hh$, the function $g-X\mathcal E g$ belongs to $H^2$ and vanishes
at every $r_k$. Hence each quotient $(g-X\mathcal E g)/B_n$ is holomorphic
and has $H^2$ norm $\norm{g-X\mathcal E g}_{H^2}$. The quotients converge locally uniformly to $(g-X\mathcal E g)/B$ away from
the nodes. Around any one node take a small circle containing no other
node. The maximum principle gives uniform convergence on its interior
as well, since the singularities are removable. The Hardy norm bound passes
to this limit, so $g-X\mathcal E g=Bh$ for some $h\in H^2$.
Multiplication by $B$ is an isometry, so $BH^2$ is closed.
This proves the orthogonal decomposition and bounded inverse for $\calJ$.
\end{proof}

With $\lambda_k=r_k^{-1}$, the isomorphism $\calJ$ of Lemma~\ref{rp1:lem:interpolation} conjugates $S_f$ to
\begin{equation}\label{rp1:eq:diagonalization}
 \calJ^{-1}S_f\calJ=U^*\oplus D,\qquad D=\operatorname{diag}(\lambda_k),
\end{equation}
where $U^*$ is the ordinary backward shift on $H^2$. Indeed $S_f(Bh)=B(h-h(0))/z$, and $S_f\ell_k=\lambda_k\ell_k$. The latter follows from
$\ell_k(0)=-1/(r_k f'(r_k))$ and direct subtraction. Boundedness extends the identity from finite sums to all $\ell^2$ vectors.

The decomposition suggests taking the new column in $X\ell^2$ and
the new row zero on $BH^2$. This leaves the ordinary backward shift
unchanged. To obtain such a row, use the adjoint of $\mathcal E$.
Since $\mathcal E\calJ(h,x)=x$, the choice $v=\mathcal E^*b$ gives
$v^*\calJ(h,x)=\langle x,b\rangle_{\ell^2}$.
For an inner inverse with upper-left block $S_f$, direct block
multiplication gives the exact reflexivity conditions
\begin{equation}\label{rp1:eq:reflexivity}
 S'TS'=S'\quad\Longleftrightarrow\quad v^*f=0\ \hbox{ and }\ s=v^*Au.
\end{equation}
Indeed $AS_f=I-f\delta_0$, where $\delta_0(g)=g(0)$, and the top row of $S'TS'$ is already $(S_f,u)$. The choice $v=\mathcal E^*b$ will make the first condition automatic. The second will be the residue moment identity.

\subsection{Finite residues and their summable limit}\label{rp1:sec:finite}
The decomposition \eqref{rp1:eq:diagonalization} leaves the backward
shift with the desired closed-disc spectrum and a diagonal part with
unwanted eigenvalues $\lambda_k>1$. We couple one scalar coordinate
to that diagonal part by an added row and column, giving an arrowhead
matrix. To see which residues to choose, write the added column as $Xa$ and
the lower functional as $b^*\mathcal E$. The scalar Schur formula in
Remark~\ref{rem:schur}, first away from the poles, gives
\[
 \Phi(1/\lambda)=\frac{f(1/\lambda)}{\lambda}
 \left(s-\lambda+\sum_{k\ge1}\frac{a_k\overline{b_k}}{\lambda-\lambda_k}\right).
\]
Thus the goal $\Phi=-1$ prescribes the function in parentheses.
We first replace $f$ in this target by a normalized finite product $f_n$.
The poles then determine $a_k\overline{b_k}$ through their residues. The estimates below pass this
finite-dimensional construction to the infinite operator.

Put
\begin{equation}\label{rp1:eq:coefficients}
 \lambda_k=r_k^{-1},\qquad c_k=\frac{1}{r_k^3 f'(r_k)},\qquad
 a_k=|c_k|^{1/2},\quad b_k=\sgn(c_k)|c_k|^{1/2},\quad
 s=\sum_{k\ge1}(r_k-r_k^{-1}).
\end{equation}
The following finite identity and estimates prove that these infinite data are admissible.

Let
\begin{equation}\label{rp1:eq:finite-data}
 f_n(z)=\frac{B_n(z)}{B_n(0)}
       =\prod_{j=1}^n\frac{1-z/r_j}{1-r_jz},\qquad
 s_n=\sum_{j=1}^n(r_j-\lambda_j),\qquad
 c_{k,n}=\frac1{r_k^3 f_n'(r_k)}\quad(k\le n),
\end{equation}
and extend $c_{k,n}=0$ when $k>n$. The scalar rational function
\begin{equation}\label{rp1:eq:hn}
 h_n(\lambda)=-\frac{\lambda}{f_n(1/\lambda)}
             =-\lambda\prod_{j=1}^n\frac{\lambda-r_j}{\lambda-\lambda_j}
\end{equation}
has the exact expansion
\begin{equation}\label{rp1:eq:pf}
 h_n(\lambda)=s_n-\lambda+\sum_{k=1}^n\frac{c_{k,n}}{\lambda-\lambda_k}.
\end{equation}
At zero, $h_n$ is understood through the removable continuation of
its product expression.

\begin{proof}[Proof of the identity]
The poles $\lambda_k$ are distinct and simple. Since
\[
 \frac d{d\lambda}f_n(1/\lambda)\bigg|_{\lambda=\lambda_k}
 =-r_k^2 f_n'(r_k),
\]
the prefactor $-\lambda$ contributes $-r_k^{-1}$, while the chain
rule gives $-r_k^2f_n'(r_k)$ in the denominator of the residue.
Their quotient is $1/(r_k^3f_n'(r_k))$, explaining the power
$r_k^{-3}$. Equivalently,
\begin{equation}\label{rp1:eq:residue-product}
 c_{k,n}=-\lambda_k(\lambda_k-r_k)
             \prod_{\substack{j\le n\\j\ne k}}
             \frac{\lambda_k-r_j}{\lambda_k-\lambda_j}.
\end{equation}
The polynomial part of $h_n$ at infinity is $-\lambda+s_n$. Subtracting the right side of \eqref{rp1:eq:pf} leaves a rational function with no poles that vanishes at infinity, so it is zero. At zero the left side is zero, and therefore
\begin{equation}\label{rp1:eq:finite-moment}
 s_n=\sum_{k=1}^n r_kc_{k,n}.
\end{equation}
Also $c_{k,n}$ has sign $(-1)^k$, as follows either from the ordered poles in \eqref{rp1:eq:residue-product} or from $f_n'(r_k)$.
\end{proof}

This is a finite-dimensional arrowhead completion. If $a_{k,n}=\sqrt{|c_{k,n}|}$, $b_{k,n}=(-1)^ka_{k,n}$ and
\[
 L_n^{\mathrm{fin}}=\begin{pmatrix}
 \operatorname{diag}(\lambda_1,\ldots,\lambda_n)&a^{(n)}\\
 (b^{(n)})^*&s_n
 \end{pmatrix},
\]
then its characteristic polynomial is
\begin{equation}\label{rp1:eq:charpoly}
 \det(\lambda I-L_n^{\mathrm{fin}})=\lambda\prod_{k=1}^n(\lambda-r_k).
\end{equation}
The Schur-complement determinant formula gives this equality off the poles, and polynomial
continuation gives it everywhere. Thus one scalar row and column
replace the finitely many reciprocal nodes by the original nodes and
zero. Equivalently, put $D_n^{\mathrm{fin}}=\diag(\lambda_1,\ldots,\lambda_n)$.
By \eqref{rp1:eq:finite-moment} the last row is
$(b^{(n)})^*(D_n^{\mathrm{fin}})^{-1}$ times the first $n$ rows, with the vectors here
restricted to their first $n$ entries. Reversing the two rectangular
factors gives $D_n^{\mathrm{fin}}+a^{(n)}(b^{(n)})^*(D_n^{\mathrm{fin}})^{-1}$. Conjugating by the
diagonal matrix with entries $a_{k,n}$ gives the Smith companion form
\cite[p.~35]{Bini}, since
\[
 \frac{c_{k,n}}{\lambda_k}
 =-\frac{\prod_{j\le n}(\lambda_k-r_j)}
          {\prod_{j\le n,\,j\ne k}(\lambda_k-\lambda_j)}.
\]

The following summability estimates produce bounded coupling
vectors and pass the partial-fraction identity \eqref{rp1:eq:pf}
to its infinite form \eqref{rp1:eq:hinfty}.

\begin{lemma}[Uniform summability and passage to the limit]\label{rp1:lem:limit}
The data in \eqref{rp1:eq:coefficients} are well-defined. There is a fixed constant $C=16/\delta_*$ such that
\begin{equation}\label{rp1:eq:domination}
 0<|c_{k,n}|\le C2^{-k}\quad(k\le n),\qquad
 0<|c_k|\le C2^{-k},\qquad \sgn(c_k)=(-1)^k.
\end{equation}
Moreover $c^{(n)}\to c$ in $\ell^1$, $a^{(n)}\to a$ and $b^{(n)}\to b$ in $\ell^2$, and
\begin{equation}\label{rp1:eq:moments}
 s_n\longrightarrow s=f'(0)=\sum_{k\ge1}r_kc_k.
\end{equation}
For $|\lambda|>1$, $\lambda\notin\{\lambda_k\}$,
\begin{equation}\label{rp1:eq:hinfty}
 s-\lambda+\sum_{k\ge1}\frac{c_k}{\lambda-\lambda_k}
 =-\frac{\lambda}{f(1/\lambda)}.
\end{equation}
\end{lemma}
\begin{proof}
Finite Blaschke products and their derivatives converge locally uniformly to $B$ and $B'$, and $B_n(0)\to\beta>0$. Hence $f_n'(r_k)\to f'(r_k)\ne0$ for every fixed $k$. Lemma~\ref{rp1:lem:separation} gives
\[
 |c_{k,n}|=\frac{B_n(0)}{r_k^3|B_n'(r_k)|}
 \le\frac{8(1-r_k^2)}{\delta_*}\le\frac{16}{\delta_*}2^{-k}.
\]
The same holds in the limit. Dominated convergence for counting measure proves $\ell^1$ convergence. The inequality
$|\sqrt x-\sqrt y|^2\le|x-y|$ for $x,y\ge0$, and the common signs, give convergence of $a^{(n)}$ to $a$ and of $b^{(n)}$ to $b$ in $\ell^2$.

Since $\lambda_k-r_k=(1-r_k^2)/r_k\le4\cdot2^{-k}$, the sums $s_n$ converge absolutely. Logarithmic differentiation of $f_n$ at zero and local derivative convergence give $s=f'(0)$. Equation~\eqref{rp1:eq:finite-moment}, the boundedness of $r_k$, and $\ell^1$ convergence give the last equality in \eqref{rp1:eq:moments}.

On a compact subset of $\{|\lambda|>1\}\setminus\{\lambda_k\}$ the distance from all $\lambda_k$ is positive, because their only accumulation point is $1$. The partial-fraction sums therefore converge uniformly, by $\ell^1$ convergence. Meanwhile $f_n(1/\lambda)\to f(1/\lambda)$ uniformly and bounded away from zero on that compact set. Taking limits in \eqref{rp1:eq:pf} proves \eqref{rp1:eq:hinfty}.
\end{proof}

\subsection{Construction of a constant zero-free function}\label{rp1:sec:construction}
\begin{theorem}[One zero direction restores radius one]\label{rp1:thm:main}
With $u=Xa$ and $v=\mathcal E^*b$, the bounded operator
\begin{equation}\label{rp1:eq:Sprime}
 S'=\begin{pmatrix}S_f&u\\v^*&s\end{pmatrix},\qquad
 S_fg=\frac{g-g(0)f}{z},\qquad v^*g=\ip{g}{v}_{\Hh},
\end{equation}
satisfies
\begin{equation}\label{rp1:eq:conclusions}
 TS'T=T,\qquad S'TS'=S',\qquad \sigma(S')=\overline\D,\qquad r(S')=1.
\end{equation}
For the function of Proposition~\ref{prop:Phi},
\begin{equation}\label{rp1:eq:phi}
 Q_\mu=\frac{f(\mu)zu-\mu u(\mu)f}{\mu-z},\qquad
 \Phi(\mu)=(s\mu-1)f(\mu)-\mu^2\ip{Q_\mu}{v}_{\Hh},
\end{equation}
one has $\Phi(\mu)=-1$ for every $\mu\in\D$.
\end{theorem}
\begin{proof}

By Lemmas~\ref{rp1:lem:interpolation} and \ref{rp1:lem:limit}, the data $u=Xa$, $v=\mathcal E^*b$, and $s$ satisfy $u,v\in\Hh$ and $s\in\C$. The normalized Blaschke product $f=B/\beta$ belongs to $\Hh$ because $B\in H^2$ and all its samples vanish. Moreover $f(0)=1$ since $\beta=B(0)>0$. Thus $S'$ is bounded, and its lower row is
\begin{equation}\label{rp1:eq:lower-row}
 v^*g=\sum_{k\ge1}e^{4^k}g(r_k)b_k.
\end{equation}
The series is absolutely convergent for each $g$, by Cauchy--Schwarz,
and its absolute value is at most $\norm b_2\norm g_{\Hh}$.
In reproducing-kernel notation,
\begin{equation}\label{rp1:eq:vseries}
 v=\sum_{k\ge1}e^{4^k}b_k k_{r_k},\qquad
 \ip{g}{k_r}_{\Hh}=g(r),
\end{equation}
where convergence follows from boundedness of $\mathcal E^*$. In fact it is
absolute because $\norm{e^{4^k}k_{r_k}}\le1$ and
$\sum|b_k|<\infty$ by \eqref{rp1:eq:domination}.

The upper-left block satisfies $S_f A=I$, so block multiplication gives $TS'T=T$. For $\mu\ne0$ with $\mu\notin\{r_k\}$, evaluation of the numerator in \eqref{rp1:eq:phi} at the sampling nodes, using $f(r_k)=0$ and $\mathcal E u=a$, gives
\[
 (EQ_\mu)_k=\frac{f(\mu)r_ka_k}{\mu-r_k}.
\]
Consequently
\begin{align}
 \Phi(\mu)
 &=f(\mu)\left(s\mu-1-\mu^2\sum_{k\ge1}\frac{r_kc_k}{\mu-r_k}\right)\label{rp1:eq:Phi-sum}\\
 &=\mu f(\mu)\left(s-\frac1\mu+\sum_{k\ge1}\frac{c_k}{1/\mu-\lambda_k}\right)
 =-1,\nonumber
\end{align}
by \eqref{rp1:eq:hinfty}. The series converges on every compact set
avoiding the nodes. As established before Proposition~\ref{prop:Phi},
$\Phi$ is holomorphic across them, so the identity theorem gives
$\Phi\equiv-1$ throughout $\D$.

There is also a direct check at every exceptional point. With $h_k=f/(z-r_k)$,
\[
 Q_{r_k}=r_ku(r_k)h_k,\qquad
 \ip{h_k}{v}=e^{4^k}f'(r_k)b_k,\qquad
 u(r_k)=e^{-4^k}a_k.
\]
Thus
\begin{equation}\label{rp1:eq:exceptional}
 \Phi(r_k)=-r_k^3 f'(r_k)a_kb_k=-r_k^3 f'(r_k)c_k=-1.
\end{equation}
At zero it is $-f(0)=-1$, completing the direct check at the
exceptional parameters.

The constant function $\Phi=-1$ is zero-free and lies outside $\Hh$,
since its sample sum diverges. Lemma~\ref{lem:no-zero-free}, whose
hypothesis is membership in $\Hh$, therefore does not apply to $\Phi$.

The full spectrum follows from the decomposition under
$\calJ\oplus I_{\C}$. Since $u=Xa$ and $v^*\calJ(h,x)=\ip{x}{b}$,
this bounded isomorphism conjugates $S'$ to
\begin{equation}\label{rp1:eq:arrowhead}
 U^*\oplus L,\qquad
 L=\begin{pmatrix}D&a\\b^*&s\end{pmatrix}
 \quad\hbox{on }\ell^2\oplus\C.
\end{equation}
For $|\lambda|>1$ off the nodes $\lambda_k$, $D-\lambda$ is invertible, and the scalar Schur complement of $L-\lambda$ is
\[
 s-\lambda-b^*(D-\lambda)^{-1}a
 =s-\lambda+\sum_k\frac{c_k}{\lambda-\lambda_k}
 =-\frac{\lambda}{f(1/\lambda)}\ne0.
\]
Hence $L-\lambda$ is invertible there.

At $\lambda=\lambda_k$, the decomposition $\ell^2=\C e_k\oplus e_k^\perp$ gives a diagonal restriction of $D-\lambda_k$ that is boundedly invertible on $e_k^\perp$, because $\lambda_k$ is isolated among the diagonal values and their limit $1$. For prescribed $(y,z)$, the equation $(L-\lambda_k)(x,t)=(y,z)$ is
\[
 (D-\lambda_k)x+at=y,\qquad b^*x+(s-\lambda_k)t=z.
\]
The $k$-th coordinate gives $t=y_k/a_k$. The other coordinates give $x_j=(y_j-a_jt)/(\lambda_j-\lambda_k)$ for $j\ne k$. The last equation gives the unique $x_k$, since $b_k\ne0$. Each operation is bounded for this fixed $k$, so this is a bounded inverse.

Thus $\sigma(L)\subseteq\overline\D$. The backward shift has spectrum
$\overline\D$. Indeed, for $|\alpha|<1$, the function $(1-\alpha z)^{-1}$
is an eigenvector with eigenvalue $\alpha$. Closedness of the spectrum
supplies the boundary, and the Neumann series excludes the exterior.
Equation~\eqref{rp1:eq:arrowhead} proves
$\sigma(S')=\overline\D$ and $r(S')=1$.

Finally $\mathcal E f=0$ gives $v^*f=0$. Also $A S_f=I-f\delta_0$ and $\mathcal E A=\operatorname{diag}(r_k)\mathcal E$, so
\[
 v^*A S_f=v^*,\qquad
 v^*A u=\sum_k r_kc_k=s.
\]
Consequently
\[
 S'TS'=\begin{pmatrix}S_f&u\\v^*A S_f&v^*A u\end{pmatrix}
       =\begin{pmatrix}S_f&u\\v^*&s\end{pmatrix}=S'.
\]
Since $\mathcal E$ is onto and $b\ne0$, $v\ne0$, so $S'$ does not preserve $\Hh\oplus0$.
\end{proof}

Thus $S'\notin\mathcal M_1$. Its norm is also worth comparing with its radius.
The identities $S_f\ell_1=2\ell_1$ and $v^*\ell_1=e^4b_1\ne0$ give
\[
 \|S'(\ell_1,0)\|^2=4\|\ell_1\|_{\Hh}^2+|v^*\ell_1|^2>4\|\ell_1\|_{\Hh}^2.
\]
Thus $\|S'\|>2$ although $r(S')=1$.

\subsection{Norm approximation and attainment}\label{rp1:sec:approximants}

The construction realizes the boundary escape of zeros described in
Remark~\ref{rem:fail}.

The approximants are constructed on the \emph{same space} $\Hh$ with the \emph{same infinite-product function} $f$. For $n\ge1$, the finite coefficient data from Subsection~\ref{rp1:sec:finite}, extended by zero, define
\[
 u_n=Xa^{(n)},\qquad v_n=\mathcal E^*b^{(n)},\qquad
 S'_n=\begin{pmatrix}S_f&u_n\\v_n^*&s_n\end{pmatrix}.
\]
Here $v_n$ is a finite linear combination of the reproducing kernels $k_{r_1},\ldots,k_{r_n}$ of $\Hh$, while $u_n$ is a finite sum of the interpolation functions. Each $S'_n$ is a bounded operator on the original $\Hh\oplus\C$.

\begin{proposition}[Norm-convergent reflexive approximants]\label{rp1:prop:approximants}
The operators $S'_n$ are reflexive inner inverses of $T$, and
\begin{align}
 \norm{S'_n-S'}&\longrightarrow0,\label{rp1:eq:Snconv}\\
 \Phi_n(\mu)&=-\frac{f(\mu)}{f_n(\mu)}
       =-\prod_{k>n}\frac{1-\mu/r_k}{1-r_k\mu},\label{rp1:eq:Phin}\\
 r(S'_n)&=r_{n+1}^{-1}>1,\qquad r(S'_n)\downarrow1.\label{rp1:eq:rn}
\end{align}
The quotient in \eqref{rp1:eq:Phin} is interpreted by its removable continuation. Its zeros are exactly the unremoved nodes $r_k$, $k>n$, and it converges locally uniformly on $\D$ to $-1$.
\end{proposition}
\begin{proof}
The convergence statements for $a^{(n)},b^{(n)},s_n$ in Lemma~\ref{rp1:lem:limit}, and boundedness of $X,\mathcal E^*$, give \eqref{rp1:eq:Snconv}. The identity $S_f A=I$ gives $TS'_nT=T$. Moreover $v_n^*f=0$ and $v_n^*A u_n=\sum_{k\le n}r_kc_{k,n}=s_n$ by \eqref{rp1:eq:finite-moment}. The block calculation in the proof of Theorem~\ref{rp1:thm:main} therefore gives $S'_nTS'_n=S'_n$.

Replacing the infinite residue data in \eqref{rp1:eq:Phi-sum} by the finite-product data $(c_{k,n},s_n)$ and using \eqref{rp1:eq:pf} gives $\Phi_n=-f/f_n$ off the finitely many removable points. Cancellation of the first $n$ Blaschke factors proves \eqref{rp1:eq:Phin} globally. Uniform convergence on compact subsets of the normalized product proves its locally uniform limit and identifies exactly the remaining zeros.

Under the same bounded isomorphism, $S'_n$ decomposes into $U^*$,
the finite arrowhead $L_n^{\mathrm{fin}}$, and the untouched tail
$\operatorname{diag}(\lambda_k)_{k>n}$.
Equation~\eqref{rp1:eq:charpoly} places the finite spectrum at
$0,r_1,\ldots,r_n$. The tail spectrum is
$\{\lambda_k:k>n\}\cup\{1\}$ and has radius $\lambda_{n+1}$.
This gives \eqref{rp1:eq:rn}. The spectrum of the limiting operator
was established directly in Theorem~\ref{rp1:thm:main}.
\end{proof}

For every $n$, $\Phi_n$ has infinitely many zeros, so $S'_n$ does
not attain radius one. The limiting operator $S'$ does attain radius
one, and its function $\Phi=-1$ has no zeros. This is the escape of
zeros from compact subsets described in Remark~\ref{rem:fail}.

\paragraph{A different approximation path.}
Remark~\ref{rem:fail} fixes $f,u,s$ and varies only $v$. For the successful data above take $\widehat v_n=\mathcal E^*P_nb$, where $P_n$ projects onto the first $n$ sequence coordinates. Then $\widehat\Phi_n\to-1$ locally uniformly and $\widehat\Phi_n(r_j)=0$ for every $j>n$. These approximants may have additional zeros and need not be reflexive. The exact tail-product and radius formulas in Proposition~\ref{rp1:prop:approximants} belong to its jointly varying finite-product data, not to this fixed-$f,u,s$ path. Neither family replaces the infinite-product function $f$ in $S_f$ by the finite-product function $f_n$.

\begin{corollary}[Attainment and the minimal dimension of a zero extension]\label{rp1:cor:attainment}
For $A\oplus0_{\C^k}$, $k\ge1$, a reflexive inner inverse of radius one exists. For the scalar extension all three reciprocal-radius suprema over $\mathcal M_1$, $\mathcal R_1$, and $\mathcal I_1$ equal one. The value is attained in $\mathcal R_1=\mathcal I_1$, but not in $\mathcal M_1$. The minimal number of added zero directions for the unpowered $A$ is exactly one.
\end{corollary}
\begin{proof}
We first establish existence. Theorem~\ref{rp1:thm:main} gives a reflexive inner inverse $S'$
of $A\oplus0_\C$ with radius one. For every $k\ge1$, the operator
$S'\oplus0_{\C^{k-1}}$ satisfies both inverse equations for
$A\oplus0_{\C^k}$ and still has radius one.

For the scalar extension $T=A\oplus0_\C$, Corollary~\ref{cor:TA}
gives $\delta(T)=1$ and reciprocal supremum one over $\mathcal I_1$.
Since $\Rinf(T)=\{0\}$, one has $\mathcal R_1=\mathcal I_1$.
Theorem~\ref{thm:M27} gives the same supremum over $\mathcal M_1$.
The operator $S'$ attains the value in $\mathcal R_1=\mathcal I_1$.

If $S\in\mathcal M_1$, its restriction to $\Hh\oplus0$ is a left
inverse $S_g$ of $A$. Lemma~\ref{lem:no-zero-free} gives
$r(S_g)>1$, and restriction of powers gives $r(S_g)\le r(S)$.
Thus the value is not attained in $\mathcal M_1$.

For the injective operator $A$, the inner-inverse equation $AGA=A$
implies $GA=I$, so no inner inverse of $A$ has radius one.
The existence already proved for $k=1$ shows that exactly one
added zero direction is necessary and sufficient.
\end{proof}
\subsection{All radii for the one-dimensional zero extension}
\begin{theorem}[All radii for the one-dimensional zero extension]\label{rp1:thm:radii}
For the fixed $T=A\oplus0_{\mathbb C}$, the spectral radii of inner inverses form exactly $[1,\infty)$. The same set is obtained if reflexivity is required. For every real $\rho\ge1$, there is a reflexive inner inverse $S_\rho$ with
\begin{equation}\label{rp1:eq:all-radius-spectrum}
\sigma(S_\rho)=\overline{\D}\cup\{\rho\},
\qquad
\Phi_\rho(\mu)=-\frac{1-\rho\mu}{1-r_1\mu}.
\end{equation}
\end{theorem}
\begin{proof}
For a fixed $\rho\ge1$, the data $f,X,\mathcal E,S_f$ remain unchanged.
Replacing the factor $\lambda-r_1$ in the numerator of $h_n$
by $\lambda-\rho$ gives
\[
\widetilde h_n(\lambda)
=h_n(\lambda)\frac{\lambda-\rho}{\lambda-r_1}
=-\lambda\,
\frac{(\lambda-\rho)\prod_{j=2}^n(\lambda-r_j)}
{\prod_{j=1}^n(\lambda-\lambda_j)}.
\]
There is no new pole at $r_1$, because its numerator factor cancels before evaluation. The residues and polynomial part are
\[
\widetilde c_{k,n}
=c_{k,n}\frac{\lambda_k-\rho}{\lambda_k-r_1},
\qquad
\widetilde s_n=s_n+\rho-r_1,
\qquad \widetilde h_n(\lambda)=-\lambda+\widetilde s_n
+\sum_{k\le n}\frac{\widetilde c_{k,n}}{\lambda-\lambda_k}.
\]
For fixed $\rho$, the coefficient multiplier is uniformly bounded, since
$\lambda_k-r_1\ge1-r_1=1/2$. Hence the required $\ell^1$ limits of the residues and $\ell^2$ limits of the real factors defined below exist. Put
\begin{equation}\label{rp1:eq:modified-residues}
\widetilde c_k=c_k\frac{\lambda_k-\rho}{\lambda_k-r_1}
=c_k\frac{1-\rho r_k}{1-r_1r_k},\qquad
\widetilde s=s+\rho-r_1.
\end{equation}
The finite identity at zero gives $\widetilde s_n=\sum_{k\le n}r_k\widetilde c_{k,n}$, so
$\widetilde s=\sum_k r_k\widetilde c_k$. Choose the real factors
\[
\widetilde a_k=\sqrt{|\widetilde c_k|},\qquad
\widetilde b_k=\sgn(\widetilde c_k)\sqrt{|\widetilde c_k|},
\]
taking both zero when the residue vanishes. The operator
\[
S_\rho=\begin{pmatrix}
S_f&X\widetilde a\\
(\mathcal E^*\widetilde b)^*&\widetilde s
\end{pmatrix}
\]
is bounded and satisfies the inner equation. Since $\mathcal E f=0$ and the modified moment identity holds, \eqref{rp1:eq:reflexivity} proves reflexivity.

For $|\lambda|>1$ with $\lambda\notin\{\lambda_k\}$,
the scalar Schur-complement expression is
\[
\widetilde h(\lambda)
=-\frac{\lambda}{f(1/\lambda)}
\frac{\lambda-\rho}{\lambda-r_1}.
\]
Multiplying by $\mu f(\mu)$ proves the formula for $\Phi_\rho$ away from the old nodes, and holomorphic continuation proves it on all of $\D$. Its denominator has no zero in $\D$. If $\rho>1$, its sole disc zero is $1/\rho$. If $\rho=1$, the zero is on the boundary and creates no exterior spectral point.

The spectral criterion in Propositions~\ref{rp3:prop:criterion} and~\ref{prop:Phi} consequently gives exactly the exterior spectral point $\rho$ when $\rho>1$. If $\rho=\lambda_j$, both $j$-th coupling coordinates vanish, leaving a decoupled eigenvector with eigenvalue $\rho$. Cancellation of the pole of the Schur-complement expression therefore does not remove that diagonal eigenvalue. On the complementary coordinates the scalar Schur complement at $\lambda_j$ is $c_j/(\lambda_j-r_1)\ne0$. This also covers $\rho=\lambda_1=2$.

The unchanged backward-shift summand supplies $\overline{\D}$, proving \eqref{rp1:eq:all-radius-spectrum}. Finally, for any inner inverse $G$, the identity $GT-I$ has finite rank. In the Calkin algebra, $xy=1$ with $x=\pi(G)$, $y=\pi(T)$, and thus $x^ny^n=1$. The norm and spectral-radius formulas give
\[
1\le r(\pi(G))\,r(\pi(T))\le r(G)\,r(T)=r(G).
\]
This excludes every radius below one.
\end{proof}

At $\rho=1$ this gives another reflexive inverse of radius one.
Its characteristic function is nonconstant, whereas
Theorem~\ref{rp1:thm:main} gives $\Phi=-1$.

\subsection{Powers and arbitrary finite nilpotent summands for this regular part}
\begin{theorem}[Powers and finite nilpotent summands for the fixed model]\label{rp1:thm:powers}
For every fixed positive integer $d$ and every $\rho\ge1$, there is a bounded reflexive inner inverse $G_{d,\rho}$ of $A^d\oplus0_{\mathbb C}$ such that
\[
 \sigma(G_{d,\rho})=\overline{\D}\cup\{\rho\}.
\]
In particular, $G_{d,1}$ has spectrum $\overline{\D}$.

More generally, let $J$ be a nilpotent operator of exact degree $d$
on a nonzero finite-dimensional space $K$, and set $T=A\oplus J$.
Exact degree implies $\dim K\ge d$. Then
\begin{equation}\label{rp1:eq:finite-nilpotent-radii}
\{r(G):T^dGT^d=T^d,\ GT^dG=G\}
=\{r(G):T^dGT^d=T^d\}=[1,\infty).
\end{equation}
In particular the target in Problem~3 $r(G)=\delta(T)^{-d}=1$ is attained.
\end{theorem}
\begin{proof}
Put $q_k=r_k^d$ and $\eta_k=q_k^{-1}$.
Lemma~\ref{pow:lem:nodes}, with $m=d$, gives the separation constant
$\delta_d>0$ for these nodes and all their finite products. Also
\[
q_k\ge2^{-d},\qquad \sum_k(1-q_k)\le d,\qquad
1-q_k^2\le2d\,2^{-k}.
\]
These are the nodes of $\mathcal B_d$ in Lemma~\ref{pow:lem:nodes}.
Put $F^{\mathrm{sc}}_d=\mathcal B_d/\mathcal B_d(0)$ and define
\[
c_k^{(d)}=\frac1{q_k^3(F^{\mathrm{sc}}_d)'(q_k)},\qquad
\tau_d=\sum_k(q_k-q_k^{-1}),
\]
with real vectors $a^{[d]},b^{[d]}$ defined by
$(a^{[d]})_k=\sqrt{|c_k^{(d)}|}$ and
$(b^{[d]})_k=\sgn(c_k^{(d)})\sqrt{|c_k^{(d)}|}$.
For $k\le n$, put
$c_{k,n}^{(d)}=1/[q_k^3(F_{d,n}^{\mathrm{sc}})'(q_k)]$, where
$F_{d,n}^{\mathrm{sc}}(z)=\prod_{j=1}^n(1-z/q_j)/(1-q_jz)$,
and put $c_{k,n}^{(d)}=0$ for $k>n$.
The finite-product derivative estimate gives the common bound
\[
|c_{k,n}^{(d)}|,\ |c_k^{(d)}|
\le K_d2^{-k},\qquad
K_d=\frac{2^{3d+1}d}{\delta_d}.
\]
The finite partial-fraction identity \eqref{rp1:eq:pf} applies after
replacing $r_k$ by $q_k$. Local convergence of the normalized finite
products and their derivatives, together with the bound $K_d2^{-k}$,
gives $\ell^1$ convergence of the residues as in
Lemma~\ref{rp1:lem:limit}. The bounds on $q_k$ give absolute
convergence of the scalar sums defining $\tau_d$. Taking limits gives two identities. The second holds for
$|\lambda|>1$ with $\lambda\notin\{\eta_k\}$.
\begin{equation}\label{rp1:eq:powered-moment}
\tau_d=\sum_k q_kc_k^{(d)},\qquad
\tau_d-\lambda+\sum_k\frac{c_k^{(d)}}{\lambda-\eta_k}
=-\frac{\lambda}{F^{\mathrm{sc}}_d(1/\lambda)}.
\end{equation}
The construction uses the original graph space $\Hh$ and the
original $f,X,\mathcal E,\calJ$. The auxiliary function $F^{\mathrm{sc}}_d$
supplies only the residue data for the powered nodes $q_k=r_k^d$.
It is not required to belong to $\Hh$. The resulting operator on
$\Hh\oplus\C$ is
\[
G_d=\begin{pmatrix}
S_f^d&Xa^{[d]}\\
(\mathcal E^*b^{[d]})^*&\tau_d
\end{pmatrix}.
\]
Since $S_f A=I$, cancellation gives $S_f^dA^d=I$. Furthermore,
\[
\calJ^{-1}S_f^d\calJ=(U^*)^d\oplus D^d,\quad
\mathcal E A^d=\diag(q_k)\mathcal E,\quad \mathcal E S_f^d=D^d\mathcal E.
\]
Consequently $G_d$ is similar to $(U^*)^d\oplus L_d$, where $L_d$ has diagonal $\diag(\eta_k)$ and the couplings from \eqref{rp1:eq:powered-moment}.
For $|\lambda|>1$ off the nodes $\eta_k$,
\eqref{rp1:eq:powered-moment} gives a nonzero Schur complement
for $L_d-\lambda I$, so this operator is invertible.
At each fixed node $\eta_k$, both coupling coordinates are nonzero
because $c_k^{(d)}\ne0$, and the remaining diagonal restriction is
boundedly invertible because $\eta_k$ is isolated among the diagonal
values and their limit $1$. The coordinate equations from the proof
of Theorem~\ref{rp1:thm:main} therefore give a bounded inverse of
$L_d-\eta_k I$. Thus $\sigma(L_d)\subseteq\overline{\D}$.
Since $(U^*)^d$ has full closed-disc spectrum,
$\sigma(G_d)=\overline{\D}$.

The inner equation follows from $S_f^dA^d=I$. If $v_d=\mathcal E^*b^{[d]}$, $u_d=Xa^{[d]}$, then
\[
v_d^*A^dS_f^d=(b^{[d]})^*\diag(q_k)D^d\mathcal E=v_d^*,
\qquad
v_d^*A^du_d=\sum_k q_kc_k^{(d)}=\tau_d.
\]
Together with $S_f^dA^d=I$, these identities prove all four
blocks of the reflexive equation.

For a prescribed $\rho\ge1$, replacing the numerator factor
$\lambda-q_1$ by $\lambda-\rho$, as in
Theorem~\ref{rp1:thm:radii}, gives the residues and scalar term
\[
\widetilde c_k^{(d)}
=c_k^{(d)}\frac{\eta_k-\rho}{\eta_k-q_1},
\qquad \widetilde \tau_d=\tau_d+\rho-q_1.
\]
For fixed $d$ and $\rho$, the bounds $1<\eta_k\le2^d$ and
$\eta_k-q_1\ge1-q_1>0$ make the multiplier bounded in $k$.
The residue bounds above therefore give the required $\ell^1$
convergence for the modified data. We define the real vectors
\[
 (\widetilde a_{d,\rho})_k=\sqrt{|\widetilde c_k^{(d)}|},\qquad
 (\widetilde b_{d,\rho})_k
 =\sgn(\widetilde c_k^{(d)})\sqrt{|\widetilde c_k^{(d)}|},
\]
taking both coordinates zero when the residue vanishes.
Both vectors belong to $\ell^2$, since their squared norms equal
$\sum_k|\widetilde c_k^{(d)}|<\infty$. Thus
\[
 G_{d,\rho}=\begin{pmatrix}
 S_f^d&X\widetilde a_{d,\rho}\\
 (\mathcal E^*\widetilde b_{d,\rho})^*&\widetilde \tau_d
 \end{pmatrix}
\]
is a bounded operator on the original space $\Hh\oplus\C$.
The identity $S_f^dA^d=I$ gives the inner equation.
The finite identity at zero and residue convergence give
$\widetilde \tau_d=\sum_k q_k\widetilde c_k^{(d)}$.
The two block identities above, with the modified data, then prove
the reflexive equation.

Under $\calJ\oplus I_{\C}$, this operator is similar to
$(U^*)^d\oplus L_{d,\rho}$, where $L_{d,\rho}$ is obtained from
$L_d$ by replacing its coupling vectors and scalar term by the
modified data. For $|\lambda|>1$ and
$\lambda\notin\{\eta_k\}$, its scalar Schur complement is
\[
 \widetilde \tau_d-\lambda
 +\sum_k\frac{\widetilde c_k^{(d)}}{\lambda-\eta_k}
 =-\frac{\lambda}{F_d^{\mathrm{sc}}(1/\lambda)}
   \frac{\lambda-\rho}{\lambda-q_1}.
\]
Off the nodes, the only possible exterior spectral point is $\rho$,
and it occurs there when $\rho>1$ is not a node.
At a node $\eta_k\ne\rho$, both coupling coordinates are nonzero,
so the coordinate inverse argument already given for $L_d-\eta_k I$
applies.

If $\rho=\eta_j$, both $j$-th coupling coordinates vanish,
and $e_j\oplus0$ remains an eigenvector of $L_{d,\rho}$ with
eigenvalue $\rho$. On the complementary coordinates the scalar
Schur complement at $\eta_j$ is obtained by cancelling the pole, giving
\[
 \lim_{\lambda\to\eta_j}
 \left[-\frac{\lambda}{F_d^{\mathrm{sc}}(1/\lambda)}
       \frac{\lambda-\eta_j}{\lambda-q_1}\right]
 =\frac{c_j^{(d)}}{\eta_j-q_1}\ne0.
\]
Hence the restriction of $L_{d,\rho}-\eta_j I$ to $e_j^\perp\oplus\C$ is invertible.
For $\rho=1$ there is no exterior spectral point.
The unchanged summand $(U^*)^d$ supplies $\overline\D$, and
therefore $\sigma(G_{d,\rho})=\overline\D\cup\{\rho\}$
for every $\rho\ge1$.

Finally $T^d=A^d\oplus0_K$. For a unit vector $e\in K$, the decomposition $K=\C e\oplus(\C e)^\perp$ makes $G_{d,\rho}\oplus0_{(\C e)^\perp}$ an operator on $\Hh\oplus K$. This direct sum satisfies both inverse equations and has radius $\rho$. The line $\C e$ need not be $J$-invariant, since $J^d=0$ on all of $K$.

For every unrestricted inner inverse $G$, injectivity of $A^d$ gives $G_{11}A^d=I$. Thus $GT^d-I$ has finite rank, because $K$ is finite-dimensional. In the Calkin algebra, $\pi(G)\pi(T^d)=1$, so the power estimate used in Theorem~\ref{rp1:thm:radii} yields
\[
1\le r(\pi(G))\,r(\pi(T))^d\le r(G)r(T)^d=r(G).
\]
This proves the lower bound in \eqref{rp1:eq:finite-nilpotent-radii}. Since $\delta(T)=1$, the choice $\rho=1$ answers Problem~3 for this model.
\end{proof}

\paragraph{Why the full inverse is not simply powered.}
The extension above recomputes the couplings. It does not use $(S')^d$ as an inner inverse of $T^d$. Already for $T_{\mathrm{ext}}=A\oplus0$,
\[
T_{\mathrm{ext}}^2(S')^2T_{\mathrm{ext}}^2
=\begin{pmatrix}
A^2+A^2u\,v^*A^2&0\\0&0
\end{pmatrix}.
\]
The additional term is nonzero because $A^2u\ne0$ and
\[
(v^*A^2)(Xe_j)=r_j^2b_j\ne0.
\]
Thus $(S')^2$ is not an inner inverse of $T_{\mathrm{ext}}^2$, although it still has radius one. The powered-node residue construction is a necessary part of this particular extension argument.

The construction is made separately for each fixed positive integer $d$. Its scalar entry satisfies
$|\tau_d|\ge2^d-2^{-d}$, so no uniform bound on the norms of these
constructed inverses is asserted as $d$ varies. The obstruction in
Section~\ref{sec:mixed-obstruction} shows that one direction is
also necessary for every $A^d$. The full statement is assembled in
Theorem~\ref{rp3:thm:main}.

\paragraph{A second route to existence at radius one.}
The diagonalization \eqref{rp1:eq:diagonalization} also brings the
existence question within the scope of Baranov and Yakubovich's theorem
on rank-one perturbations \cite[Theorem~1.2 and Lemma~5.1]{BY}.
Here are the details for a fixed $d\ge1$. Put $D_d=D^d$ and
$t_k=(r_k^{-d}-1)^{-1}$. The operator $D_d-I$ is compact self-adjoint
with simple nonzero eigenvalues $t_k^{-1}$ and zero kernel.
Convexity of $x\mapsto(1-x)^{-d}-1$, which vanishes at zero, gives
$t_{k+1}\ge2t_k$. Hence
\[
 P(z)=\prod_{k\ge1}(1-z/t_k),\qquad
 t_k|P'(t_k)|\ge\prod_{j\ge1}(1-2^{-j})>0.
\]
Indeed the factors with index less than $k$ have modulus at least one
at $t_k$. Splitting the product into the factors with $t_k\le R$
and those with $t_k>R$ gives $\log\max_{|z|=R}|P(z)|=O(\log^2(2+R))$.
There are $O(\log(2+R))$ factors in the first group and
$\sum_{t_k>R}R/t_k\le2$. Thus $P$ has exponential type zero and
$\int_{\mathbb R}\log^+|P(x)|\,(1+x^2)^{-1}\,dx<\infty$.
It is of Cartwright class and $\sum_k(t_k^2|P'(t_k)|)^{-1}<\infty$.

The cited results give $a,w\in\ell^2$ such that $D_d-I+aw^*$ is
quasinilpotent. Set $b^*=w^*D_d$ and $s=w^*a$. In sampling coordinates
the required block is
\[
 \begin{pmatrix}D_d&a\\ b^*&s\end{pmatrix}
 =\begin{pmatrix}I\\ w^*\end{pmatrix}\begin{pmatrix}D_d&a\end{pmatrix}.
\]
The reversed product $D_d+aw^*$ has spectrum $\{1\}$, so the block
has no spectral point outside $\{0,1\}$ by the identity for the nonzero
spectra of two products in opposite orders. Taking $u=Xa$, $v=\mathcal E^*b$
and using $s=b^*D_d^{-1}a$ gives exactly the two lower block identities
in the proof of Theorem~\ref{rp1:thm:powers}. With upper-left block
$S_f^d$ this yields a reflexive inner inverse of radius one.
The residue calculation above specifies the characteristic function
for $d=1$ and gives the approximants of
Proposition~\ref{rp1:prop:approximants}.

\section{The sharp threshold and nilpotent attachments}\label{sec:rp3}
With the multiplier $A$ from Section~\ref{sec:weighted-model}, the
model family for finite integers $m,q\ge1$ and $k\ge0$ is
\begin{equation}\label{rp3:eq:model}
 B_{m,q,k}=(A^m)^{\oplus q}\oplus0_{\C^k},
 \qquad T_{q,k}=B_{1,q,k}.
\end{equation}
For $k=0$ this denotes $(A^m)^{\oplus q}$ alone.

\begin{theorem}[Exact threshold for powers and finite copies]\label{rp3:thm:main}
For every finite $m,q\ge1$ and $k\ge0$,
\begin{equation}\label{rp3:eq:radii}
\begin{aligned}
 \{r(G):B_{m,q,k}GB_{m,q,k}=B_{m,q,k}\}
 &=\{r(G):B_{m,q,k}GB_{m,q,k}=B_{m,q,k},\ GB_{m,q,k}G=G\}\\
 &=\begin{cases}
      (1,\infty),&k<q,\\
      [1,\infty),&k\ge q.
    \end{cases}
\end{aligned}
\end{equation}
When $k<q$, every inner inverse has infinitely many distinct exterior
eigenvalues, isolated and of finite algebraic multiplicity, whose
accumulation points lie on $\mathbb T$. Every inner inverse has
Fredholm essential spectrum $\mathbb T$.
The minimum number of zero directions required for radius-one
attainment is exactly $q$, with or without reflexivity.

For $k\ge1$, $B_{m,q,k}$ has exact quasi-Fredholm degree one,
$\delta(B_{m,q,k})=1$, zero hyper-range, kernel dimension $k$,
range codimension $mq+k$, and index $-mq$.
For $k=0$ it is regular, of degree zero.
\end{theorem}
\begin{proof}
By Lemma~\ref{pow:lem:similarity},
\[
 (A^m)^{\oplus q}
 \sim C_m^{\oplus q}\oplus U^{\oplus q(m-1)}.
\]
The direct sum of this similarity with the identity on $\C^k$
bijects the inner inverse classes and preserves reflexivity and spectra.
The mixed-space obstruction in Proposition~\ref{mix:prop:nonattainment}
with $p=q(m-1)$ therefore proves nonattainment and infinitely many
exterior eigenvalues for $k<q$. Proposition~\ref{rp3:prop:criterion}
gives $r(G)\ge1$ for every finite $k$.
The essential-spectrum and discreteness conclusions follow from
Corollary~\ref{mix:cor:essential}.

To obtain all radii above one, fix $\rho>1$ and put
$\alpha=\rho^{1/m}>1$. Choose $n_0$ such that $r_{n_0+1}>1/\alpha$
and define
\[
 f_\alpha(z)=\frac{(1-\alpha z)B_{>n_0}(z)}{B_{>n_0}(0)},
 \qquad
 B_{>n_0}(z)=\prod_{j>n_0}\frac{r_j-z}{1-r_jz}.
\]
The function is bounded analytic, has only finitely many nonzero
samples, and satisfies $f_\alpha\in\Hh$ and $f_\alpha(0)=1$.
Its zeros are $1/\alpha$ and the tail nodes $r_j$, $j>n_0$.
The scalar instance of Proposition~\ref{rp3:prop:criterion}, with
$m=q=1$ and $p=k=0$, identifies the exterior spectrum of
$L=S_{f_\alpha}$ with the reciprocals of those zeros. Hence
$r(L)=\alpha$. Since $LA=I$, successive cancellation and spectral
mapping give
\[
 L^mA^m=I,\qquad r(L^m)=\rho.
\]
Thus $(L^m)^{\oplus q}\oplus0_{\C^k}$ is a reflexive inner inverse
of $B_{m,q,k}$ of radius $\rho$ for every finite $k$.

If $k\ge q$, the direct sum of $q$ radius-one reflexive inverses
of $A^m\oplus0_\C$ from Theorem~\ref{rp1:thm:powers},
together with zero on the remaining $k-q$ directions,
is a reflexive inverse of $B_{m,q,k}$ after reordering the summands.
Its spectrum is $\overline\D$.
These constructions and the lower bound give \eqref{rp3:eq:radii}.

Proposition~\ref{prop:model-properties} gives that $A^m$ is bounded
below, has zero hyper-range, range codimension $m$, and generalized
spectrum $\mathbb T$. Its $q$-fold direct sum remains bounded below,
has zero hyper-range and generalized spectrum $\mathbb T$, and has
range codimension $mq$.
For $k\ge1$, the zero-block pole and
\eqref{eq:local-left-inverse} give
\[
 \sigma_g(B_{m,q,k})=\mathbb T\cup\{0\},\qquad
 \delta(B_{m,q,k})=1.
\]
The kernel is $0\oplus\C^k$ and is not contained in the range.
The Kato-plus-zero decomposition therefore has exact degree one.
The stated dimensions and index follow. For $k=0$ the operator
is bounded below and regular.
\end{proof}

For each finite $k$ the infimum is one. When $k<q$ it is never attained, yet every radius $\rho>1$ occurs. Thus there is no uniform gap above one.
The constants in the obstruction may depend on the fixed inverse
and on $m,q,k$.

\subsection{Nilpotent attachments and exact degree}
\begin{corollary}[Nilpotent attachments to any finite number of copies]
\label{rp3:cor:nilpotent}
Let $q\ge1$ be finite, let $J$ be nilpotent of positive exact degree
$d$ on a nonzero Hilbert space $K$, and set $T=A^{\oplus q}\oplus J$.
In the separable setting, $\delta(T)=1$ and the unrestricted and
reflexive radius sets for inner inverses of $T^d$ coincide. Their
common value is
\[
 \begin{cases}
 (1,\infty),&k:=\dim K<q,\\
 [1,\infty),&q\le k<\infty,\\
 [0,\infty),&\dim K=\infty.
 \end{cases}
\]
In the finite-dimensional cases $1\le d\le k$. When $k<q$, every
inner inverse of $T^d$ has infinitely many distinct eigenvalues
outside $\overline\D$.
\end{corollary}
\begin{proof}
The block generalized spectrum gives $\delta(T)=1$, and
\[
 T^d=(A^d)^{\oplus q}\oplus0_K.
\]
For finite-dimensional $K$, Theorem~\ref{rp3:thm:main} with $m=d$
gives the two finite-dimensional radius sets and the exterior-eigenvalue
conclusion. For infinite-dimensional separable $K$, the regular
part $A^{\oplus q}$ is nonzero, so Proposition~\ref{prop:allradii}
gives both radius sets as $[0,\infty)$. Exact nilpotent degree gives
$d\le k$ in finite dimension.
\end{proof}

In particular, adjoining a nilpotent summand to $A^{\oplus2}$
fails to attain the target in Problem~3 exactly when $\dim K=1$.
Then necessarily $d=1$. More generally, for every $k\ge d\ge1$,
a nilpotent operator $J$ of exact degree $d$ on $\C^k$, together
with $q=k+1$ regular copies, gives a negative example
$T=A^{\oplus(k+1)}\oplus J$ of Problem~3 with precisely that
nilpotent dimension and degree.
Such a $J$ exists, for example as one nilpotent Jordan block of
size $d$ and $k-d$ zero directions. The bounded-below regular
part has zero kernel, while a longest nilpotent chain of $J$
shows that the degree of $T$ is exactly $d$.

\subsection{Equal numerical data and different attainment}
\begin{example}[Equal index and different attainment]\label{rp3:ex:index}
Consider
\[
 \widetilde T=A^2\oplus0_\C=B_{2,1,1},\qquad
 T_{2,1}=A^{\oplus2}\oplus0_\C=B_{1,2,1}.
\]
Both have kernel dimension one, range codimension three, index
$-2$, exact degree one, zero hyper-range, and $\delta=1$.
Theorem~\ref{rp3:thm:main} gives radius-one attainment for
$\widetilde T$ and nonattainment for $T_{2,1}$, even when all
bounded mixing is permitted. Theorem~\ref{rp1:thm:powers} supplies a reflexive inner inverse
of $\widetilde T$ with spectrum $\overline\D$.

The similarity $A^2\sim C_2\oplus U$ explains the difference.
The square $A^2$ has one weighted coordinate, whereas $A^{\oplus2}$ has two.
Both regular parts are injective and have range codimension two.
The determinant obstruction retains the number of weighted coordinates.
Thus index, kernel and cokernel dimensions, exact degree, and
$\delta$ do not determine prescribed-radius attainment.
\end{example}

\section{What determines attainment?}
We return to the two operators at the start of the paper. Passing from
$A$ to $A^2$ doubles the range codimension but leaves one weighted
coordinate. Taking two copies doubles both numbers. In the determinant
estimate the decisive exponent is $q-k$. The ordinary Hardy coordinates
change the polynomial factor only. This is why one extra direction
suffices in precisely one of the two examples.

For an infinite-dimensional nilpotent summand, Theorem~\ref{main:hyperrange}
gives a different test. If $S\in\mathcal R_d$, then $S|_W$ is a right inverse of
$T_0^d|_W$. Every such right inverse extends to an element of
$\mathcal R_d^{\mathrm{ref}}$ of the same spectral radius. The remaining question of attainment in those
invariant classes belongs entirely to the restriction.

\begin{remark}[The scalar completion and its approximants]\label{q:Phi}
For $A\oplus0_\C$, Theorem~\ref{rp1:thm:main} gives a reflexive
inverse with $\Phi=-1$, and Theorem~\ref{rp1:thm:radii} gives every
radius $\rho\ge1$. The finite combinations of reproducing kernels in
Remark~\ref{rem:fail} cannot make $\Phi$ zero-free. In the
approximants of Proposition~\ref{rp1:prop:approximants}, the zeros
escape toward the boundary. Attainment holds reflexively in
$\mathcal R_1=\mathcal I_1$, while preservation of the original
regular summand prevents it.
\end{remark}

\begin{remark}[Dimension and degree in negative examples]
\label{q:general-finiteP3}
For every $k\ge d\ge1$, Corollary~\ref{rp3:cor:nilpotent} gives
a negative example of Problem~3 with nilpotent dimension $k$
and exact degree $d$, by using $k+1$ copies of $A$. Its
hyper-range is zero, and its reciprocal supremum over
$\mathcal R_d=\mathcal I_d$ is one. Thus Problem~2 is affirmative
although the radius in Problem~3 is not attained.
\end{remark}

\begin{question}[General regular parts]
\label{q:stabilization-classification}
Which Kato operators $C$ have the prescribed-radius property of Problem~3
for every $T=C\oplus J$ with $J$ nilpotent on a nonzero finite-dimensional
space? More precisely, for a fixed positive integer $d$, what determines
the least $k\ge0$, if one exists, for which $C^d\oplus0_{\C^k}$ has an
inner inverse of radius $\dist(0,\sigma_g(C))^{-d}$?
\end{question}
The answer to the first question is affirmative for $C$ exactly when this minimum exists and is at most $d$ for every
$d\ge1$. Indeed, a nilpotent block of degree $d$ needs at least $d$
dimensions, a single Jordan block uses exactly $d$, and an inner inverse
extends by zero on any further zero summand.
For $C=(A^m)^{\oplus q}$, we have $C^d=(A^{md})^{\oplus q}$. Theorem~\ref{rp3:thm:main} therefore gives the minimum $q$ for every $d\ge1$. Example~\ref{rp3:ex:index}
shows why the listed numerical Fredholm data are insufficient for
a general answer.

\Needspace{13\baselineskip}
\section*{Acknowledgment}
The author would like to acknowledge the valuable resources and support provided by the library of the Harish-Chandra Research Institute (HRI), Prayagraj (Allahabad), India, during his five-year visiting period at the institute. Work on the problems from the paper of Prof. Mbekhta, as well as part of the principal ideas pertaining to this program, was conceived sometime around 2018. This support was greatly facilitated by the then-director, Prof. Pinaki Majumdar, to whom the author is infinitely grateful, as those years played a foundational role in his unhindered mathematical and scientific pursuits. The author also expresses his immense gratitude to Prof. Ilya Spitkovsky (NYU Abu Dhabi) for his continued academic support. Finally, the author is thankful to his students at various universities for supplying him with several useful monographs and papers after he moved away from HRI.

\Needspace{26\baselineskip}

\end{document}